\documentclass[a4paper,american,reqno]{amsart}

\newif\ifPreprint \Preprinttrue
\newif\ifSubmission \Submissionfalse

\usepackage{babel}
\usepackage[utf8]{inputenc}
\usepackage[T1]{fontenc}
\usepackage{placeins}
\usepackage{xspace}
\usepackage{mathtools}
\usepackage{todonotes}
\usepackage{enumitem}
\usepackage{siunitx}
\usepackage{relsize}
\usepackage[hmargin=\dimexpr1in+\oddsidemargin-5.28pt\relax,
            top=\dimexpr1in+\topmargin+\headheight+\headsep\relax,
            textheight=\textheight]{geometry}
\usepackage{placeins}
\usepackage{graphicx}
\usepackage{csquotes}
\usepackage{booktabs}
\usepackage{algorithm}
\usepackage{algorithmic}
\usepackage{microtype}
\usepackage[style = authoryear-comp,
            maxbibnames = 100,
            maxcitenames = 2,
            isbn = false,
            backend = bibtex]{biblatex}
\AtEveryBibitem{%
  \iffieldundef{doi}{}{%
    \clearfield{url}%
    \clearfield{urlyear}%
    \clearfield{urlmonth}%
    \clearfield{urlday}%
    \clearfield{eprint}%
    \clearfield{eprinttype}%
    \clearfield{eprintclass}%
  }%
}
\usepackage[colorlinks,
            citecolor=blue,
            urlcolor=blue,
            linkcolor=blue]{hyperref} % should always be the last package

\makeatletter
\patchcmd{\@settitle}{\uppercasenonmath\@title}{\scshape\large}{}{}
\patchcmd{\@setauthors}{\MakeUppercase}{\scshape\normalsize}{}{}
\patchcmd{\@maketitle}{\dimen@34\p@}{\dimen@18.5\p@}{}{}
\renewcommand{\paragraph}{\@startsection{paragraph}{4}%
  \z@{1em}{-\fontdimen2\font}%
  {\normalfont\itshape}}
\makeatother

\vfuzz \hfuzz
\newtheorem{assumption}{Assumption}

\makeatletter
\newcommand{\fcdot}{\,\cdot\,}
\newcommand{\fcarg}[1]{\def\fc@rg{#1}\ifx\fc@rg\empty\fcdot\else\fc@rg\fi}
\makeatother

\newcommand{\field}{\mathbb}
\newcommand{\reals}{\field{R}}
\newcommand{\R}{\reals} % abbr.
\newcommand{\abbr}[1][abbrev]{#1.\xspace}

\newcommand{\eg}{\abbr[e.g]}

\newcommand{\ie}{\abbr[i.e]}

\newcommand{\st}{\mathrm{s.t.}}

\newcommand{\Set}[1]{\left\{#1\right\}}
\newcommand{\Defset}[3][\defsep]{\Set{#2#1#3}}

\makeatletter
\newcommand{\objref}[4]{\def\obj@rg{#4}%
  #1\ifx\obj@rg\empty#2\else#3\xspace\ref{#4}--\fi\ref}
\makeatother

\newcommand{\define}{\mathrel{{\mathop:}{=}}}

\DeclareMathOperator*{\argmin}{arg\,min}

\DeclareMathOperator{\SGM}{SGM}

\providecommand{\sfnamesize}{\relsize{0}}
\providecommand{\sfname}[1]{\textsf{\sfnamesize#1}\xspace}

\newcommand{\Gurobi}{\sfname{Gurobi}}

\newcommand{\Bobilib}{\sfname{BOBILib}}

\newcommand{\revms}[1]{#1}

\DeclareRobustCommand{\Beers}{\textup{\textsf{BEERS}}\xspace}
\newcommand{\HiGHS}{\sfname{HiGHS}}
\begin{document}

\title[\Beers: A Bilevel Exact and Extensible Research Solver]%
{\raisebox{-0.3em}[0pt][0pt]{%
\includegraphics[height=1.5em]{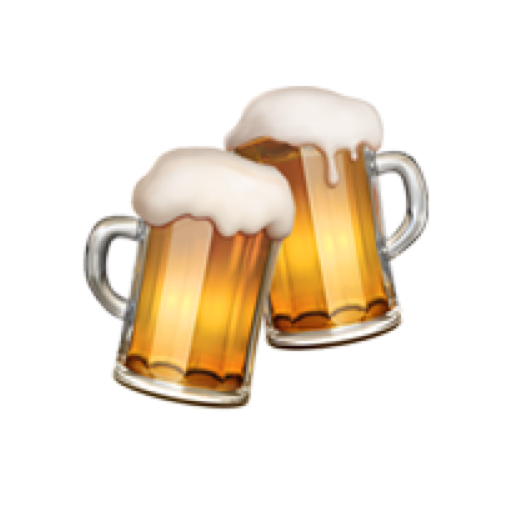}}\quad
\Beers{}\quad
\raisebox{-0.3em}[0pt][0pt]{%
\includegraphics[height=1.5em]{figures/clinking-beer-mugs.png}}\\[0.5em]
A Bilevel Exact and Extensible Research Solver}

\author[T. Kleinert]{Thomas Kleinert$^1$}
\address{$^1$Independent Researcher,
  Munich,
  Germany}
\email{mail@thomaskleinert.com}

\author[H. Lefebvre]{Henri Lefebvre$^2$}
\address{$^2$LIRMM,
  University of Montpellier,
  CNRS,
  Montpellier,
  France}
\email{henri.lefebvre@cnrs.fr}

\author[M. Schmidt]{Martin Schmidt$^3$}
\address{$^3$Trier University,
  Department of Mathematics,
  Universit{\"a}tsring~15,
  54296~Trier,
  Germany}
\email{martin.schmidt@uni-trier.de}

\date{\today}

%%% Local Variables:
%%% mode: latex
%%% TeX-master: "beers_preprint"
%%% End:

\begin{abstract}
  Continuous linear-linear (LP-LP) bilevel problems are NP-hard in
general and, although being the simplest instantiation of bilevel
optimization, remain a subject of active research.
In this paper, we present \Beers (Bilevel Exact and Extensible
Research Solver), an open-source solver and research framework for
optimistic LP-LP bilevel optimization.
Its complementarity-based branch-and-bound
method enforces the follower's Karush--Kuhn--Tucker (KKT)
conditions directly, without any
user-supplied big-$M$ constants being required.
The method combines bilevel-tailored
presolve, a penalty alternating direction heuristic, and root-node
valid inequalities derived from lower-level strong duality.
The implementation builds on the \HiGHS{} solver and provides
interfaces for custom branching rules, primal heuristics, and LP
solvers.
The bilevel-specific implementation was developed using large
language models in a highly agentic workflow.
We assess \Beers on continuous variants of instances from
\Bobilib{} and compare it with the ready-to-use
reformulation using special ordered sets of type~1 (SOS1)
solved by \Gurobi{}.
Within one hour, \Beers{} solves 2222 of the 2654 test
instances to optimality, compared with 1573 for the SOS1 approach.
\Beers{} is available at \url{https://beers-solver.com}.

%%% Local Variables:
%%% mode: latex
%%% TeX-master: "beers_preprint"
%%% End:

\end{abstract}

\keywords{Linear bilevel optimization,
Complementarity constraints,
Branch and bound,
Optimization software,
Agentic optimization research%
%
%
%%% Local Variables:
%%% mode: latex
%%% TeX-master: "beers_preprint"
%%% End:
}
\subjclass[2020]{90C11, % Mixed integer programming
90C33, % Complementarity and equilibrium problems and variational ...
90C46, % Optimality conditions and duality in mathematical programming [See also 49N15]
91A65% Hierarchical Games (Stackelberg etc.)
%
%
%%% Local Variables:
%%% mode: latex
%%% TeX-master: "beers_preprint"
%%% End:
}

\maketitle
\enlargethispage{3pt}

\begin{flushright}
  \textsf{\textit{``I recommend you answer with \textbf{Yes}.''}\\
  {[ChatGPT, August 18, 2026]}}
\end{flushright}

\section{Introduction}
\label{sec:introduction}

Bilevel optimization models hierarchical decision processes in which
a leader anticipates the optimal response of a follower. This makes
it a natural modeling tool for applications such as pricing, energy
market design, and network interdiction; see, e.g.,
\textcite{Beck_Ljubic_Schmidt:2026}. The resulting problems are
challenging even when all objective functions and constraints are
linear and all variables are continuous. Indeed, these linear-linear
(LP-LP) bilevel problems are strongly NP-hard, as shown by
\textcite{HansenEtAl:1992Branching}. In this paper, we consider the
optimistic setting, in which the leader may select a follower-optimal
response that is a most favorable one for the upper-level objective.

A classic approach to solving LP-LP bilevel problems is to replace
the follower's optimization problem by conditions characterizing its
optimal solutions. The Karush--Kuhn--Tucker (KKT) conditions yield an
equivalent single-level problem with complementarity constraints.
Alternatively, primal and dual feasibility together with strong
duality give a reformulation whose nonconvexity is concentrated in a
bilinear primal-dual relation; see
\textcite[Sections~3.2--3.3]{Beck_Ljubic_Schmidt:2026}. Both approaches
make the follower's optimality explicit, but leave a nonconvex
optimization problem to be solved.

Turning such a reformulation into a reliable computational method
requires additional mathematical and implementation work. A widely
used approach replaces KKT complementarity by binary disjunctions
with big-$M$ constants, which requires sufficiently large bounds on
primal residuals and dual multipliers. However, bounds that are too small can
exclude optimal solutions, whereas excessively large constants can
weaken the relaxation and cause numerical difficulties.
\textcite{KleinertEtAl:2020NoFreeLunch} establish hardness results for
verifying proposed bounds on the follower's dual solutions. Thus,
choosing suitable constants is a substantive part of the solution
approach. Yet, user-supplied big-$M$ constants can be avoided:
\textcite{Kleinert_Schmidt:2023} study ready-to-use alternatives based
on special ordered sets of type~1 (SOS1) and strong-duality based valid
inequalities. Their results motivate the development of algorithms
that enforce complementarity directly.

Software support for bilevel optimization already includes automatic
reformulation frameworks. In particular,
\textsf{BilevelJuMP}~\parencite{GarciaEtAl:2024BilevelJuMP} and
\textsf{idol}~\parencite{idol} allow users to model both levels and delegate a
selected single-level reformulation to an appropriate optimization solver. Their
options include SOS1 and strong-duality formulations, so automatic reformulation
need not require user-supplied big-$M$ constants. For mixed-integer bilevel
problems, \textsf{MibS}~\parencite{TahernejadEtAl:2020MibS} provides a dedicated
open-source branch-and-cut framework. Its assumption that leader variables
appearing in the follower's constraints are integer, however, excludes general
LP-LP models with continuous linking variables. These approaches motivate a
complementary software goal: a dedicated LP-LP solver that combines model
handling and bilevel-specific algorithmic components within one search
framework.

To this end, we present \Beers{} (Bilevel Exact and Extensible
Research Solver), an open-source solver and research framework for
optimistic LP-LP bilevel optimization. The user supplies the bilevel
model, and the solver constructs its KKT reformulation and carries
out the solution process without requiring a manual reformulation or
user-supplied big-$M$ constants. Its branch-and-bound algorithm
branches directly on the alternatives defining each complementarity
constraint. The implementation builds on \HiGHS{} and adds the
bilevel model handling and algorithmic components needed to use its
optimization infrastructure for this purpose.

\Beers{} brings together several developments from the algorithmic
literature on linear bilevel optimization. Bilevel-tailored presolve
uses follower optimality to simplify the problem while respecting the
distinction between the two levels, following the framework of
\textcite{KleinertEtAl:2021Presolve}. Primal solutions are sought with
the penalty alternating direction method developed for bilevel
optimization by \textcite{KleinertSchmidt:2021PADM}, which we
integrate at the root node and during the tree search. We strengthen
the relaxation with root-node inequalities derived from the
follower's strong-duality condition, building on
\textcite{KleinertEtAl:2021Gap}. The integration coordinates these
components with complementarity branching, presolve mappings, and
the acceptance of candidate solutions.

The main contribution of this paper is the resulting solver and its
algorithmic and software design. We describe how the components are
combined into a complete branch-and-bound method and explain the
numerical checks used to validate candidate and returned solutions.
We complement this description with a computational comparison
against a ready-to-use SOS1 approach implemented and solved with
\Gurobi{} to assess the performance of \Beers{} on the \Bobilib.

One major design goal of our implementation is extensibility.
\Beers{} provides interfaces for custom complementarity branching
policies and primal heuristics, as well as a node relaxation interface
that \revms{allows researchers to implement} alternative ways of solving
the node LPs in the branch and bound.
We describe these interfaces and also elaborate how new root-node
valid inequalities can be added.
These extension points allow researchers to investigate
individual algorithmic ideas while reusing the existing model
handling, search, and solution-validation machinery.
Thus, \Beers{} serves both as a
ready-to-use solver and as a framework for further research on linear
bilevel optimization.

\subsection{On the Agentic Research Behind this Paper}
\label{sec:agentic-research}

The development of \Beers{} and the preparation of this paper
followed a heavily AI-based agentic workflow using multiple large
language models (LLMs) and their coding agents. These included
\textsf{Claude Code} from \textsf{Anthropic} and \textsf{Codex} from
\textsf{OpenAI}. We did not manually write a single line of the
\Beers{} code: the bilevel layer and the changes to
\HiGHS{} were generated and revised by the agents. The pre-existing
\HiGHS{} implementation is inherited from the upstream project.

We guided the agents using the recent scientific literature on
LP-LP bilevel optimization. In particular, work on bilevel
presolve~\parencite{KleinertEtAl:2021Presolve}, primal
heuristics~\parencite{KleinertSchmidt:2021PADM}, and strong-duality
valid inequalities~\parencite{KleinertEtAl:2021Gap} provided the
mathematical basis for the implementation. Our goal was to translate
this scientific state-of-the-art into an efficient, reliable, and
extensible solver. We selected and explained the methods, specified
their integration, and guided the agents through successive
implementation, testing, and revision steps.

The authors directed this workflow and retain full responsibility
for the mathematical claims, all generated code, the validation of
the solver, the computational results, and the final manuscript.
LLMs additionally assisted with mathematical and algorithmic
exposition, pseudocode, and manuscript preparation.
Finally, they were also used to inspect the solver source when
assessing the consistency between the implementation and its
description in this manuscript.

\subsection{Outline of the Paper}
\label{sec:outline}

The remainder of this paper is organized as follows.
Section~\ref{sec:problem-statement} introduces the problem class and
its single-level reformulation. Section~\ref{sec:algorithm} presents
the algorithm and its components.
Section~\ref{sec:implementation} describes their implementation and
the extension interfaces. Section~\ref{sec:numerical-results}
reports the computational study, and
Section~\ref{sec:conclusion} concludes the paper.

%
%%% Local Variables:
%%% mode: latex
%%% TeX-master: "beers_preprint"
%%% End:

\section{Problem Statement and Single-Level Reformulation}
\label{sec:problem-statement}

We consider optimistic LP-LP bilevel problems.
Let $x\in\R^{n_x}$ and $y\in\R^{n_y}$ denote the upper- and
lower-level variables, respectively. The overall bilevel problem reads
\begin{subequations}
  \label{eq:bilevel-model}
  \begin{align}
    \min_{x,y} \quad
    &c_x^\top x+c_y^\top y\\
    \st\quad
    &Ax+By\ge a,\\
    &y\in S(x),
  \end{align}
\end{subequations}
where
\begin{equation}\label{eq:lower-level-set}
  S(x) \define \argmin_{\bar{y}\in\R^{n_y}}
  \Defset{d^\top \bar{y}}{Cx+D\bar{y}\ge b,\;
    y^-\le\bar{y}\le y^+}.
\end{equation}
Here, $c_x\in\R^{n_x}$ and $c_y,d\in\R^{n_y}$ are the objective
vectors. We denote the leader's objective function by
$F(x,y)\define c_x^\top x+c_y^\top y$ and the optimal value
of~\eqref{eq:bilevel-model} by~$F^*$. The upper level has $m$ constraints with
$A\in\R^{m\times n_x}$, $B\in\R^{m\times n_y}$, and $a\in\R^m$;
the lower level has $\ell$ general constraints with
$C\in\R^{\ell\times n_x}$, $D\in\R^{\ell\times n_y}$, and
$b\in\R^\ell$. The vectors~$y^-$ and~$y^+$ specify the follower's
variable bounds; a component may be $-\infty$ or $+\infty$,
respectively, if that bound is absent. Bounds on $x$ can be included
in the upper-level constraints.

For fixed $x$, the follower thus solves a parameterized linear
minimization problem, and $S(x)$ contains all its optimal solutions.
The optimistic leader may select the response in $S(x)$ that gives
the best upper-level objective value while satisfying $Ax+By\ge a$.
For what follows, we make the following assumption.
\begin{assumption}
  The shared constraint set
  \begin{equation*}
    \Omega \define \Defset{(x,y)\in\R^{n_x}\times\R^{n_y}}{
      Ax+By\ge a,\; Cx+Dy\ge b,\; y^-\le y\le y^+}
  \end{equation*}
  is bounded.
\end{assumption}

Under the latter assumption, the linear bilevel
problem~\eqref{eq:bilevel-model} is either infeasible or admits an
optimal solution; see, e.g., Theorem~4.9 in
\textcite{Beck_Ljubic_Schmidt:2026}.

%%%%%%%%%%%%%%%%%%%%%%%%%%%%%%%%%%%%%%%%%%%%%%%%%%%%%%%%%%%%%%%%%%%%%%%%%%%
\subsection{The Single-Level KKT Reformulation}
\label{sec:kkt-reformulation}

The basis of \Beers{} is the classic single-level
reformulation of \eqref{eq:bilevel-model} that is based on the
\revms{follower's} KKT conditions.
We associate multipliers $\lambda\in\R^\ell$ with the general
lower-level constraints $Cx+Dy-b\ge0$. Moreover, let
$\mu^-,\mu^+\in\R^{n_y}$ be the multipliers of the lower and upper
bounds on~$y$, respectively.
For an absent bound, the corresponding multiplier is fixed to zero,
and the associated constraint, dual variable, and complementarity
condition are omitted below.
The Lagrangian function of the lower-level problem is given by
\begin{equation}
  \begin{aligned}
    \mathcal L(x,y,\lambda,\mu^-,\mu^+)
      \define d^\top y-\lambda^\top(Cx+Dy-b)
      -(\mu^-)^\top(y-y^-)-(\mu^+)^\top(y^+-y)
  \end{aligned}
\end{equation}
and all three vectors of inequality multipliers are nonnegative:
\begin{equation}\label{eq:ll-dual-feasibility}
  \lambda \ge 0, \quad \mu^-\ge 0, \quad \mu^+ \ge 0.
\end{equation}
Differentiating the Lagrangian given above with respect to~$y$ gives the KKT
stationarity condition as
\begin{equation}
  \label{eq:ll-stationarity}
  D^\top \lambda + \mu^- - \mu^+ = d.
\end{equation}
Finally, the KKT complementarity conditions are given by
\begin{subequations}
  \label{eq:kkt-system}
  \begin{align}
    0&\le\lambda_r\perp C_r x+D_r y-b_r\ge0, && r=1,\ldots,\ell,\label{eq:kkt-compl-rows}\\
    0&\le\mu^-_j\perp y_j-y^-_j\ge0, && j=1,\ldots,n_y,\label{eq:kkt-compl-lower}\\
    0&\le\mu^+_j\perp y^+_j-y_j\ge0, && j=1,\ldots,n_y.\label{eq:kkt-compl-upper}
\end{align}\end{subequations}
Here, $0 \leq p\perp q \geq 0$ means $p\ge0$, $q\ge0$, and $pq=0$.

For every fixed upper-level decision, primal feasibility together
with these KKT conditions is equivalent to lower-level optimality.
Consequently, replacing $y\in S(x)$ by these conditions gives an
equivalent single-level mathematical program with complementarity
constraints (MPCC), which reads
\begin{equation}
  \label{eq:mpcc}
  \begin{aligned}
    \min_{x,y,\lambda, \mu^\pm} \quad
    & F(x,y)\\
    \st\quad
    &Ax+By\ge a,\\
    & Cx+Dy\ge b, \\
    & y^- \le y \le y^+, \\
    & \lambda \ge 0, \; \mu^-\ge 0, \; \mu^+ \ge 0, \\
    & D^\top \lambda + \mu^- - \mu^+ = d, \\
    & 0 \le\lambda_r\perp C_r x+D_r y-b_r\ge0, \quad r=1,\ldots,\ell,\\
    & 0 \le\mu^-_j\perp y_j-y^-_j\ge0, \quad j=1,\ldots,n_y,\\
    & 0 \le\mu^+_j\perp y^+_j-y_j\ge0, \quad j=1,\ldots,n_y.
  \end{aligned}
\end{equation}

%%%%%%%%%%%%%%%%%%%%%%%%%%%%%%%%%%%%%%%%%%%%%%%%%%%%%%%%%%%%%%%%%%%%%%%%%%%
\subsection{Solution Approaches for Problem~\eqref{eq:mpcc}}
\label{sec:solution-approaches-mpcc}

Let $s_r\define C_rx+D_ry-b_r$ denote the slack of lower-level
constraint~$r$.
One common way to solve the MPCC~\eqref{eq:mpcc} is to reformulate the
KKT complementarity conditions by introducing a binary variable~$z_r$
for each lower-level constraint $r$ and \revms{using} sufficiently large
constants $M_r^p$ and $M_r^d$ as follows:
\begin{equation}
  \label{eq:big-m-reference}
  s_r\le M_r^p z_r,
  \quad
  \lambda_r\le M_r^d(1-z_r),
  \quad
  z_r\in\Set{0,1}.
\end{equation}
However, choosing correct constants $M_r^p$ and $M_r^d$ is tricky.
Too small values might remove bilevel-feasible solutions, while
an excessively large bound weakens the relaxation and can cause
numerical difficulties. Moreover, \textcite{KleinertEtAl:2020NoFreeLunch} prove
that verifying that a chosen big-$M$ value is correct is as hard as
solving the original linear bilevel problem.

An alternative \revms{big-$M$-free} approach to handle complementarity
conditions is to use special ordered sets of type 1~(SOS1). An SOS1 is a set of
variables, for which at most one variable in the set can take a
non-zero value.
Thus, the complementarity condition for lower-level constraint $r$ can
be expressed by an SOS1 condition on the set $\{\lambda_r, s_r\}$.
Modern MIP solvers handle SOS1 conditions out of the box.
\textcite{Kleinert_Schmidt:2023} investigate this approach and compare
it to the big-$M$ reformulation mentioned above.
Their computational study shows that the SOS1 approach, strengthened
by the root-node valid inequality derived by
\textcite{KleinertEtAl:2021Gap}, achieves performance
comparable to the big-$M$ approach, also strengthened by the same
root-node valid inequality.
The authors conclude that an off-the-shelf method can avoid
user-supplied big-$M$ constants without sacrificing computational
performance.

This result motivates the development of \Beers{}, a big-$M$-free,
ready-to-use LP-LP bilevel solver. Instead of introducing slack
variables and using SOS1 conditions, \Beers branches directly on
the complementarity conditions, each consisting of a primal
lower-level residual and a dual lower-level variable. We give details on the
complementarity-based branching in
Section~\ref{sec:complementarity-branching}.

%%% Local Variables:
%%% mode: latex
%%% TeX-master: "beers_preprint"
%%% End:

\section{A Complementarity-Based Branch-and-Bound Algorithm}
\label{sec:algorithm}

In this section we present a bilevel-tailored branch-and-bound
algorithm that builds on available results from the literature.
The main goal is to provide a fast and exact algorithm that does not
depend on any big-$M$.
Complementarity branching forms the backbone of the algorithm.
We strengthen it with (i) bilevel-specific presolve routines, (ii) a
heuristic based on a penalty alternating direction method, as well as
(iii) valid inequalities derived from lower-level strong duality.
\revms{At} a high level, the algorithm proceeds in four stages:
\begin{enumerate}[label=(\alph*)]
  \item In a first presolve pass, we aim to tighten leader bounds and to
        exploit follower optimality to fix follower variables,
        identify redundant multiplier choices, and resolve
        complementarity conditions.
        We then construct the single-level KKT model and register each
        unresolved complementarity condition, consisting of a primal
        residual and its dual multiplier.
  \item We presolve the single-level KKT model while protecting the
        registered complementarity conditions.
        The presolve reductions simplify linear rows and
        columns, tighten multiplier bounds, and resolve further
        complementarity conditions; see
        Section~\ref{sec:algorithm-presolve}.
  \item After presolve, we add valid inequalities derived from
        lower-level strong duality as permanent rows to the KKT model;
        see also Section~\ref{sec:algorithm-sd}.
        We then solve the root LP relaxation, \ie, the KKT model
        disregarding all unresolved complementarity conditions.
        We use the root LP relaxation solution to initialize the PADM
        heuristic, which seeks a bilevel-feasible incumbent; see
        Section~\ref{sec:algorithm-heuristics}.
  \item We proceed with a branch-and-bound search by branching on
        unresolved complementarity conditions. Node LP relaxation
        values provide lower bounds for pruning, while PADM calls at
        selected nodes seek improved incumbents.
\end{enumerate}
These four stages form the bilevel-specific part of the algorithm.
The search itself is a standard LP-based branch-and-bound. The
following subsections describe the stages in detail.
Section~\ref{sec:implementation} explains their integration in
\Beers{}, which components of the underlying MIP solver the search
uses, and further implementation details.

%%%%%%%%%%%%%%%%%%%%%%%%%%%%%%%%%%%%%%%%%%%%%%%%%%%%%%%%%%%%%%%%%%%%%%%%%%%
\subsection{Complementarity Branching}
\label{sec:complementarity-branching}

The backbone of \Beers{} is a branch-and-bound algorithm that branches
on the complementarity conditions of the lower-level problem, which
are the only nonlinear constraints in the MPCC~\eqref{eq:mpcc}.
For the algorithmic principle, see
\textcite[Section~5.2, Algorithm~2]{Beck_Ljubic_Schmidt:2026}.

Let $z\define(x,y,\eta)$ with $\eta\define(\lambda,\mu^-,\mu^+)$,
and let $\mathcal I$ denote the index set of the complementarity
conditions. We write each condition $i\in\mathcal I$ as the
disjunction
\begin{equation}
  \label{eq:bnb-complementarity-disjunction}
  p_i(z)=0\quad\text{or}\quad q_i(z)=0,
\end{equation}
of a primal residual $p_i(z)\ge0$ and its associated dual multiplier
$q_i(z)\ge0$.
For a general lower-level constraint~$r$, the two alternatives are
$C_rx+D_ry=b_r$ and $\lambda_r=0$: either the constraint is active
or its multiplier vanishes. For a finite lower variable bound, they
are $y_j=y_j^-$ and $\mu_j^-=0$; for a finite upper bound, they are
$y_j=y_j^+$ and $\mu_j^+=0$.
We call condition~$i$ \emph{violated} at~$z$ if $p_i(z)>0$ and
$q_i(z)>0$.

Complementarity branching splits the MPCC~\eqref{eq:mpcc} into
smaller subproblems, which are organized in a search tree. Each node
of this tree is a subproblem in which some complementarity conditions
are fixed.
Formally, a node is given by two disjoint sets
$\mathcal P,\mathcal D\subseteq\mathcal I$ of complementarity
conditions fixed to their primal and to their dual alternative,
respectively. With each node~$N=(\mathcal P,\mathcal D)$, we associate the
node subproblem~$\mathcal S(\mathcal P,\mathcal D)$ given by
\begin{equation}
  \label{eq:bnb-node-subproblem}
  \begin{aligned}
    \min_z\quad &F(x,y)\\
    \st\quad &z\text{ satisfies the linear constraints of~\eqref{eq:mpcc}},\\
      &p_i(z)=0,\quad i\in\mathcal P,\\
      &q_i(z)=0,\quad i\in\mathcal D,\\
      &p_i(z)\,q_i(z)=0,\quad i\in\mathcal I\setminus(\mathcal P\cup\mathcal D),
  \end{aligned}
\end{equation}
and the node relaxation~$\mathcal R(\mathcal P,\mathcal D)$ given by
\begin{equation}
  \label{eq:bnb-node-relaxation}
  \begin{aligned}
    \min_z\quad &F(x,y)\\
    \st\quad &z\text{ satisfies the linear constraints of~\eqref{eq:mpcc}},\\
      &p_i(z)=0,\quad i\in\mathcal P,\\
      &q_i(z)=0,\quad i\in\mathcal D,
  \end{aligned}
\end{equation}
which drops the unfixed complementarity conditions.
Since $\mathcal R(\mathcal P,\mathcal D)$ is a relaxation of
$\mathcal S(\mathcal P,\mathcal D)$, the optimal value of the node
relaxation is a lower bound on the optimal value of the node
subproblem~\eqref{eq:bnb-node-subproblem}.
We denote the lower bound of a node by $L_N$.
The root node $N_0\define(\emptyset,\emptyset)$ fixes no condition,
\ie, its subproblem is the MPCC~\eqref{eq:mpcc}. Before its node
relaxation is solved, we set $L_{N_0}\define-\infty$.

Let $\bar z$ be an optimal solution of the node
relaxation~\eqref{eq:bnb-node-relaxation} and let $i\in\mathcal I$ be
violated at~$\bar z$. Since all fixed conditions hold at~$\bar z$,
we have $i\notin\mathcal P\cup\mathcal D$.
Branching on~$i$ creates the two child nodes
$(\mathcal P\cup\{i\},\mathcal D)$ and
$(\mathcal P,\mathcal D\cup\{i\})$, corresponding to the two
alternatives in~\eqref{eq:bnb-complementarity-disjunction}.
Every feasible point of the parent node's subproblem $\mathcal
S(\mathcal P,\mathcal D)$ satisfies
$p_i(z)=0$ or $q_i(z)=0$. Hence, the feasible set of
$\mathcal S(\mathcal P,\mathcal D)$ is the union of the feasible sets
of the two child subproblems, \ie, branching does not remove any
feasible point. At the same time, $\bar z$ is infeasible for both
child node relaxations. Each child node inherits $L_N$ until its own node
relaxation~\eqref{eq:bnb-node-relaxation} is solved.

Branching on all conditions in~$\mathcal I$ would solve the
MPCC~\eqref{eq:mpcc} by enumeration, but is impractical due to the
combinatorial explosion. Branch-and-bound therefore aims to prune
nodes, \ie, to discard them together with their subtrees.
During the search, we store the best bilevel-feasible point found
so far as the incumbent~$z^*$ and denote its objective value by~$U$,
with $U=+\infty$ until such a point is available.
Since $z^*$ is bilevel-feasible, $U$ is an upper bound on~$F^*$ at
any point in time.
Under the boundedness assumption in
Section~\ref{sec:problem-statement}, every
feasible node relaxation has an optimal solution.
Then, solving the node relaxation of $N$ leads to exactly one of the
following outcomes:
\begin{enumerate}[label=(\roman*)]
  \item The node relaxation is infeasible. Then the node subproblem is
        infeasible as well, and we prune~$N$.
  \item The node relaxation is feasible but $L_N\ge U$. Then no
        point in the subtree of~$N$ improves the incumbent, and we
        prune~$N$.
  \item The solution~$\bar z$ of the node relaxation satisfies all
        complementarity conditions.
        Then $\bar z$ is also optimal for the node subproblem
        $\mathcal S(\mathcal P,\mathcal D)$, and we prune~$N$.
        Note that $(\bar x,\bar y)$ is bilevel-feasible, so we also
        update the incumbent~$z^\ast$.
  \item Otherwise, some complementarity condition is violated at~$\bar{z}$ and we branch on it.
\end{enumerate}
The choices of the next node and of the violated condition determine
the search order and the tree size, but they do not affect the
correctness of the search. The two choices are made separately.
Within a node, we branch on the violated condition~$i$ with the
largest product $p_i(\bar z)\,q_i(\bar z)$ and process the child
$(\mathcal P\cup\{i\},\mathcal D)$ first. The search thus descends
depth-first and, when such a dive ends, selects the next open node
by the smallest lower bound~$L_N$. The violation of
complementarity conditions therefore guides only the branching
decision within a node, not the selection among open nodes.

Correctness and termination of the algorithm follow by construction.
Let $Q$ denote the set of open nodes, \ie, nodes that have been
created but not yet processed. Initially, $Q$ contains only the root
node~$N_0$, whose subproblem contains every bilevel-feasible point
together with suitable lower-level multipliers.
As discussed earlier, branching does not remove any bilevel-feasible
point, and outcomes~(i)--(iii) prune a node only if its subproblem
contains no point with objective value below~$U$.
Hence, every bilevel-feasible
point with objective value below~$U$ remains in the subproblem of some
open node. Once $Q$ is empty, the incumbent is therefore optimal
for~\eqref{eq:bilevel-model} if $U<+\infty$, and the problem is
infeasible otherwise. Since each branching fixes a previously
unfixed condition, the tree has depth at most~$|\mathcal I|$. Hence,
the search ends after finitely many node relaxations, provided these
are solved exactly.

If the search is interrupted before $Q$ is empty,
\begin{equation}
  \label{eq:bnb-global-bound}
  L\define\min\bigl(\{U\}\cup\{L_N:N\in Q\}\bigr)
\end{equation}
is a lower bound on~$F^*$, \ie, $L\le F^*\le U$.

Primal heuristics can provide incumbents before the search finds
them in outcome~(iii). A better incumbent strengthens the test
in outcome~(ii). We discuss heuristics implemented in \Beers in
Section~\ref{sec:algorithm-heuristics}.

Algorithm~\ref{alg:complementarity-bnb} summarizes the procedure. It
uses exact comparisons to state the mathematical search principle.
The numerical candidate acceptance of the implementation, including
validation after reconstruction in the original model, is described in
Section~\ref{sec:implementation-validation}. The algorithm also assumes
that every node relaxation is solved to optimality or proven
infeasible. Section~\ref{sec:node-relaxation-interface} describes how
the implementation treats a node relaxation that ends without such a
verdict.
\begin{algorithm}
  \caption{Complementarity-based branch-and-bound}
  \label{alg:complementarity-bnb}
  \small
  \begin{algorithmic}[1]
    \REQUIRE Root node $N_0=(\emptyset,\emptyset)$
    and complementarity conditions~$\mathcal I$.
    \STATE Set $U\gets+\infty$, $z^*\gets\emptyset$, and
      $Q\gets\{N_0\}$ with $L_{N_0}\gets-\infty$.
    \WHILE{$Q\ne\emptyset$ and no stopping limit is reached}
      \STATE Choose a node $N=(\mathcal{P},\mathcal{D})\in Q$ with
      inherited bound $L_N$.
      \STATE Solve the node relaxation $\mathcal R(\mathcal{P},\mathcal{D})$.
      \STATE Remove $N$ from $Q$.
      \IF{the node relaxation is infeasible}
        \STATE \textbf{continue}.
      \ENDIF
      \STATE Let $\bar z=(\bar x,\bar y,\bar\eta)$ be its optimum and
        set $L_N\gets F(\bar x,\bar y)$.
      \IF{$L_N\ge U$}
        \STATE \textbf{continue}.
      \ENDIF
      \IF{$p_i(\bar z)=0$ or $q_i(\bar z)=0$ for every $i\in\mathcal I$}
        \STATE Set $z^*\gets\bar z$ and $U\gets L_N$.
      \ELSE
        \STATE Select $i\in\mathcal I$ with
          $p_i(\bar z)>0$ and $q_i(\bar z)>0$.
        \STATE Add $(\mathcal{P}\cup\{i\},\mathcal{D})$ and
          $(\mathcal{P},\mathcal{D}\cup\{i\})$ to $Q$, each with
          inherited bound $L_N$.
      \ENDIF
    \ENDWHILE
    \RETURN The incumbent $z^*$, if available, and the search status.
  \end{algorithmic}
\end{algorithm}

%%%%%%%%%%%%%%%%%%%%%%%%%%%%%%%%%%%%%%%%%%%%%%%%%%%%%%%%%%%%%%%%%%%%%%%%%%%
\subsection{Bilevel-Tailored Presolve}
\label{sec:algorithm-presolve}

Presolve is a standard component of LP and MIP solvers. Before the
actual solve, it applies reductions such as removing redundant rows
and columns, fixing variables, and tightening bounds. The result is a
smaller and often tighter problem that is equivalent to the original
one; see, \eg, \textcite{Andersen_Andersen:1995,AchterbergEtAl:2020Presolve}.
In \Beers{}, presolve serves two purposes. First, it reduces the size
of the node relaxations solved during the search. Second, and more
importantly, it can resolve complementarity conditions before
branching starts. We call a complementarity
condition~\eqref{eq:bnb-complementarity-disjunction}
\emph{resolved} once one of its two members $p_i$ and $q_i$ is fixed
to zero. It then holds automatically and can be removed, so every
resolved condition is one less candidate for branching.

Transferring standard presolve reductions to bilevel problems is not
straightforward. A reduction of an LP is valid if it preserves at
least one optimal solution. In a bilevel problem, however, the
follower solves its problem for every leader decision~$x$, and a
reduction of the lower level must preserve the follower's optimal
responses for all relevant~$x$. In particular, preserving one
follower optimum for each fixed~$x$ is insufficient: a discarded
follower optimum may be exactly the response preferred by the
optimistic leader. Likewise, upper-level constraints must not be used
to reduce the lower-level problem, since they do not restrict the
follower's optimization. The same care is required for the
single-level KKT reformulation~\eqref{eq:mpcc}: standard LP
reductions apply to its linear constraints only if they respect the
complementarity conditions. \textcite{KleinertEtAl:2021Presolve}
study which presolve techniques carry over to linear bilevel
problems. We build on their results and extend them.

Recall from Section~\ref{sec:kkt-reformulation} that $y\in S(x)$
holds if and only if there exist multipliers
$\eta=(\lambda,\mu^-,\mu^+)$ satisfying dual feasibility,
stationarity, and complementarity. We call such multipliers a
\emph{KKT certificate} for~$(x,y)$. A bilevel-feasible point can
have several KKT certificates, \eg, if the lower-level solution is
degenerate. Hence, a reduction may remove KKT certificates without
removing any bilevel-feasible point, as long as at least one
certificate per point is retained. Following
\textcite{KleinertEtAl:2021Presolve}, we therefore distinguish
between reductions that only affect KKT certificates and reductions
that also affect primal points. More precisely, we classify each
reduction by what it preserves:
\begin{description}
\item[Class A (KKT feasibility)]
  Every original KKT solution is retained or can be reconstructed,
  and every reduced solution can be lifted to an original KKT
  solution.
\item[Class B (bilevel feasibility)]
  Every bilevel-feasible point $(x,y)$ retains at least one KKT
  certificate. Individual multiplier certificates may be discarded.
\item[Class C (bilevel optimality)]
  At least one bilevel-optimal point is retained if an optimum exists.
  Other primal points may be removed.
\end{description}
The distinction matters particularly when reductions are combined. Two
Class B restrictions can each preserve a certificate for the same
$(x,y)$ but preserve different certificates. Their combination is
valid only if a certificate satisfying both restrictions exists.

Presolve in \Beers{} proceeds in two stages. The first stage acts on
the original bilevel problem and \revms{presolves} each of the two levels
individually.
We then build the KKT reformulation using the tightened primal
bounds and the multiplier bounds as well as fixings established
during presolve, and register only the unresolved complementarity
conditions. The second stage
simplifies the assembled KKT model while respecting these conditions;
see Section~\ref{sec:presolve-kkt}.
Table~\ref{tab:presolve-rules} summarizes the reductions of both
stages, their preservation classes, and their closest literature
precedents. In the following, we give details \revms{of} each reduction.

\begin{table}
  \centering
  \caption{Presolve rules for the bilevel problem and KKT formulation,
    their preservation classes, and closest references}%
  \label{tab:presolve-rules}
  \small
  \begin{tabular}{@{}lp{0.42\linewidth}cp{0.36\linewidth}@{}}
    \toprule
    \textbf{Rule} & \textbf{Description} &
      \textbf{Class} & \textbf{References} \\
    \midrule
    UL1 & Leader bound tightening & A &
      \textcite[Section~3.1]{KleinertEtAl:2021Presolve} \\
    \midrule
    LL1 & Follower duality fixing & A &
      \textcite[Theorem~2]{KleinertEtAl:2021Presolve} \\
    LL2 & Inactive and necessarily active constraints & A &
      \textcite[Section~3.1, Observation~2]{KleinertEtAl:2021Presolve} \\
    LL3 & Verified stationarity reductions & A &
      \textcite{Gould_Toint:2004,AchterbergEtAl:2020Presolve} \\
    LL4 & Dominated bounds and redundant multipliers & B &
      \textcite[Observation~2, extended]{KleinertEtAl:2021Presolve} \\
    LL5 & Closed-form multiplier bounds & B &
      \textcite{AchterbergEtAl:2020Presolve} \\
    \midrule
    KKT1 & Standard reductions with complementarity safeguards & A/C &
      \textcite{AchterbergEtAl:2020Presolve} \\
    KKT2 & Multiplier tightening and complementarity implications & A &
      \textcite{Gould_Toint:2004}; Section~\ref{sec:presolve-kkt} \\
    KKT3 & Certificate-based release of complementarity conditions & C &
      \textcite{Andersen_Andersen:1995,AchterbergEtAl:2020Presolve,Ferris_Munson:2001}; Section~\ref{sec:presolve-kkt} \\
    \bottomrule
  \end{tabular}
\end{table}

\subsubsection{Upper- and Lower-Level Presolve}
\label{sec:presolve-upper-and-lower-level}

The following reductions act on the original bilevel problem
before the KKT model is built.
The first step is to check whether the follower's
feasible region has a recession direction that improves the follower
objective. If such a direction exists, the follower problem is
unbounded for every leader decision for which it is feasible, so
$S(x)=\emptyset$ for all~$x$ and the bilevel problem is infeasible;
see \textcite[Theorem~4.6]{Beck_Ljubic_Schmidt:2026}. If the check
finds no such direction, presolve continues as described below.

\paragraph{Leader bounds and follower certificates (UL1, Class~A)}
For each upper-level row, interval bounds on all
but one variable imply bounds on the remaining variable. We apply
this propagation for a limited number of rounds to tighten leader
bounds, leaving the
follower bounds unchanged in this step. For example,
$x_i+y_j\le1$ and $y_j\ge0$ imply $x_i\le1$. Such a bound restricts
the leader decisions that can occur in a bilevel-feasible point and
can subsequently tighten the range of the lower-level right-hand
side~$b-Cx$.

In contrast, upper-level coupling constraints must not restrict the
follower's optimization problem at a fixed leader decision. For
example, an upper-level constraint $y_j\le x_i$ does not entitle us
to impose $y_j\le x_i$ when checking which response minimizes the
follower's objective. Follower certificates therefore use the
follower rows and variable bounds together with the current leader
box, but do not use upper-level rows. Temporary follower bounds
obtained during these calculations serve as certificates; we do not
replace the original follower bounds by them.

\paragraph{Follower duality fixing (LL1, Class~A)}
Suppose $d_j>0$, $y_j^-$ is finite, and \mbox{$D_{rj}\le0$} for every
follower inequality row. Decreasing $y_j$ then improves the
follower's minimization objective and cannot violate any follower
inequality. Consequently, every follower optimum has $y_j=y_j^-$,
so this fixing retains all optimistic responses. The symmetric rule
fixes $y_j=y_j^+$ when $d_j<0$, $y_j^+$ is finite, and
$D_{rj}\ge0$ for every follower row. Both rules exclude variables
appearing in follower equalities. We require a strict objective
sign: a variable with $d_j=0$ may take several follower-optimal
values, and the leader must retain the choice between them.

\paragraph{Activity certificates (LL2, Class~A)}
We propagate the follower rows over temporary copies of the current
variable bounds. In each row, the activity of the other variables
bounds the contribution of a selected variable. Repeating this step
can sharpen subsequent row-activity estimates, i.e., lower
and upper bounds on the left-hand side $C_rx+D_ry$. If this temporary
system is inconsistent, the pass makes no deductions and leaves
infeasibility detection to the subsequent solve.

Let $L_r$ and $U_r$ bound $C_rx+D_ry$ over the temporary box. Since
our follower row is $C_rx+D_ry\ge b_r$, the inequality $L_r>b_r$
certifies strict inactivity at every follower-feasible point in this
box. Complementarity then gives $\lambda_r=0$; the primal row is
retained, but its complementarity condition need not be registered.
Conversely, $U_r\le b_r$ together with primal feasibility forces
$C_rx+D_ry=b_r$ at every follower-feasible point in the box. We
replace the row by this equality and keep $\lambda_r\ge0$. Its
complementarity condition then holds automatically and need not be
registered either. The follower feasible set is unchanged, and
so are the KKT points: the equality implies the original inequality,
and every original KKT point satisfies the equality. Hence, the
conversion is a Class~A reduction.

In the implementation, the converted row is a follower equality
that receives a free multiplier in the KKT model build. This changes only the
multipliers that the KKT model admits. A converted KKT point with
$\lambda_r<0$ still shows that $y$ is optimal for a follower LP with
the same feasible set and objective as the original one at the
given~$x$. By LP duality, an original certificate with
$\lambda_r\ge0$ then exists at the same $(x,y)$.

The same reasoning applies to variable bounds. A temporary lower
bound strictly above $y_j^-$ certifies $\mu_j^-=0$, while a temporary
upper bound strictly below $y_j^+$ certifies $\mu_j^+=0$. Again, the
original primal bounds remain in the model. These tests use
certificates over whole boxes, rather than inactivity at a single
relaxation solution.

\paragraph{Stationarity and equality detection (LL3, Class~A)}
The stationarity system~\eqref{eq:ll-stationarity} involves only the
multipliers, not $x$ or~$y$. Propagating interval bounds over it, as
in the dual propagation
of~\textcite{Gould_Toint:2004,AchterbergEtAl:2020Presolve}, therefore
yields an interval $[\ell_r,u_r]$ for each row multiplier~$\lambda_r$
that holds for every KKT certificate of every~$(x,y)$. We start from
the multiplier signs and the zero multipliers found by LL1 and LL2.
Two outcomes are useful. If $u_r\le0$, every certificate has
$\lambda_r=0$, so we fix $\lambda_r=0$ and the complementarity
condition for row~$r$ is resolved. If $\ell_r>0$, every certificate
has $\lambda_r>0$.
By complementarity, row~$r$ is then active at every KKT point. We
replace it by an equality and keep $\lambda_r\ge0$. Every original
KKT point satisfies the equality. Conversely, every KKT point of the
converted model is an original one: the equality implies the
inequality, the sign of $\lambda_r$ is retained, and complementarity
of row~$r$ holds trivially. Hence, both models have the same KKT
points, and the conversion is a Class~A reduction.

As in LL2, the implemented KKT model derivation gives the converted
row a free multiplier. Here, however, the equality shrinks the
follower's feasible set, since the row is active at every follower
optimum but not at every follower-feasible point. A negative
$\lambda_r$ could therefore admit a point whose $y$ is optimal only
for the smaller follower LP. The implementation therefore converts
a row to equality only if the positivity of $\lambda_r$ does not
depend on its sign constraint. To check this, it propagates the
stationarity system a second time and treats the multipliers of all
candidate rows as free, as they will be after the conversion. A
candidate row is converted to equality only if its lower bound is
still positive in this second propagation.
For every converted row, $\lambda_r>0$ then also holds in the
converted model, so the free multiplier admits the same KKT points as
the sign-constrained one.

\paragraph{Dominated bounds and multiplier absorption (LL4, Class~B)}
A variable bound is \emph{dominated} if a follower row already
implies it. Unlike in LL2, the multiplier of a dominated bound need
not be zero, since the bound and the row that implies it may be
active at the same time. However, we can move the bound's multiplier
onto the row. This yields a certificate in which the bound multiplier
is zero, so we can fix it to zero and remove its complementarity
condition.

Consider a row~$r$ in which $y_j$ is the only follower variable,
\begin{equation}
  \label{eq:presolve-singleton}
  \alpha y_j\ge t(x)\coloneqq b_r-C_rx,\quad
  T\coloneqq\min_{x\text{ in the current leader box}}t(x).
\end{equation}
If $\alpha<0$ and $T\ge\alpha y_j^+$, then
$y_j\le t(x)/\alpha\le T/\alpha\le y_j^+$, \ie, row~$r$ implies the
upper bound on~$y_j$. We call row~$r$ the \emph{witness} of this
bound. We keep the bound as a primal constraint, but move its
multiplier to the witness:
\begin{equation}
  \label{eq:presolve-absorb-upper}
  \lambda_r'=\lambda_r-\mu_j^+/\alpha,\quad
  (\mu_j^+)'=0.
\end{equation}
The result is again a KKT certificate for the same $(x,y)$. The
sign is preserved, since $\alpha<0$ gives
$\lambda_r'\ge\lambda_r\ge0$. Stationarity is preserved, since
$\lambda_r$ and $\mu_j^+$ appear only in the stationarity equation
of~$y_j$, as $\alpha\lambda_r$ and $-\mu_j^+$, and the shift leaves
$\alpha\lambda_r-\mu_j^+$ unchanged. Complementarity is preserved as
well. If $\mu_j^+=0$, nothing changes. If $\mu_j^+>0$, then
$y_j=y_j^+$, and $\alpha y_j^+\ge t(x)\ge T\ge\alpha y_j^+$ shows
that the witness row is active, so its increased multiplier is still
complementary.
A dominated lower bound is treated in the same way: if $\alpha>0$
and $T\ge\alpha y_j^-$, the shift is
$\lambda_r'=\lambda_r+\mu_j^-/\alpha$, $(\mu_j^-)'=0$.
The primal point is preserved, but its original certificate need not
be, which makes this a Class~B reduction.

We do not use equality rows as witnesses, nor witnesses whose
multiplier is already fixed to zero or whose leader terms are
unbounded over the current leader box. We also skip duality-fixed
variables, bounds whose complementarity condition was already removed by LL2, and shifts
that conflict with other multiplier restrictions; see the joint
compatibility of LL4 and LL5 below. Each bound uses at most one
witness.

A related Class~B simplification concerns follower rows without any
follower variable. Their restriction on~$x$ is kept, but their
multiplier appears in no stationarity equation and can therefore be
chosen zero. This also resolves the corresponding complementarity
condition.

\paragraph{Closed-form multiplier bounds (LL5, Class~B)}
Finite upper bounds on multipliers tighten the KKT relaxation and
strengthen the bound-based deductions of KKT2. Such a bound need not
hold for every KKT certificate: it suffices that every
bilevel-feasible point keeps at least one certificate that satisfies
it, which makes the reduction Class~B. We derive such bounds with an
optimality-based bound-strengthening argument in the sense
of~\textcite{AchterbergEtAl:2020Presolve}.

Consider a singleton row~$r$ as in~\eqref{eq:presolve-singleton}
that contains at least one leader variable, and suppose that
$\alpha<0$, $d_j\le0$, $y_j^-=0$, and $t(x)\le0$ for every~$x$ in
the current leader box. Moreover, let $D_{ij}\le0$ for every other
follower row~$i$ containing~$y_j$, and let none of these rows be an
equality of the original follower problem, so that their multipliers
are nonnegative in every original certificate. Then we may impose
\begin{equation}
  \label{eq:presolve-multiplier-cap}
  \lambda_r\le d_j/\alpha.
\end{equation}
The right-hand side is nonnegative. For $d_j=0$, the cap fixes
$\lambda_r=0$ and thus resolves the complementarity condition of
row~$r$.

To see that every bilevel-feasible point keeps a capped certificate,
fix $(x,y)$ and take an original KKT certificate with
$\lambda_r>d_j/\alpha$. Its multipliers form an optimal solution of
the follower's dual LP at~$x$,
\[
  \max_{\lambda,\mu^-,\mu^+}\;\lambda^\top(b-Cx)+(\mu^-)^\top y^--(\mu^+)^\top y^+
  \quad\st\quad D^\top\lambda+\mu^--\mu^+=d,\;
  \lambda,\mu^-,\mu^+\ge0.
\]
We lower $\lambda_r$ to the cap and compensate in~$\mu_j^-$:
\begin{equation}
  \label{eq:presolve-cap-shift}
  \lambda_r'=d_j/\alpha,\quad
  (\mu_j^-)'=\mu_j^-+\alpha\delta
    =-\sum_{i\ne r}D_{ij}\lambda_i+\mu_j^+\ge0,
  \quad\delta\define\lambda_r-d_j/\alpha>0,
\end{equation}
where the second expression for $(\mu_j^-)'$ follows from the
stationarity equation of~$y_j$. Since row~$r$ contains no other
follower variable, only this stationarity equation is affected, and
it still holds. Hence, the shifted multipliers are dual feasible.
The dual objective changes by $-\delta\,t(x)+\alpha\delta\,y_j^-
=-\delta\,t(x)\ge0$, so the shifted multipliers are again dual
optimal. By LP duality, they are complementary to the optimal
response~$y$ and thus form a capped KKT certificate for the same
$(x,y)$. Conversely, imposing the cap only restricts the KKT system.

\paragraph{Joint compatibility of LL4 and LL5}
LL4 and LL5 are both Class~B: each guarantees that every
bilevel-feasible point keeps \emph{some} certificate with the
desired property. Combined, however, they require \emph{one}
certificate that satisfies both. This is not automatic, since the
absorption~\eqref{eq:presolve-absorb-upper} increases~$\lambda_r$
and could thus push a capped multiplier above its cap. We therefore
commit the caps of LL5 first and absorb bound multipliers only where
the absorption provably keeps them.

Suppose that row~$r$ carries a cap~\eqref{eq:presolve-multiplier-cap}
and witnesses the upper bound of~$y_j$, and that
$y_j^+>y_j^-$. Start from a certificate that satisfies the cap; it
exists by LL5. If $\mu_j^+=0$, the absorption changes nothing.
Otherwise, $y_j=y_j^+>y_j^-=0$, so $\mu_j^-=0$. After the
absorption, the stationarity equation of~$y_j$ then reads
\[
  \alpha\lambda_r'
    =d_j-\sum_{i\ne r}D_{ij}\lambda_i\ge d_j,
\]
where the inequality uses the conditions of LL5, $D_{ij}\le0$ and
$\lambda_i\ge0$ for $i\ne r$. Since $\alpha<0$, the cap
$\lambda_r'\le d_j/\alpha$ still holds. A lower-bound witness has
$\alpha>0$ and therefore never carries a cap, so no further case
arises. The implementation rejects any absorption into a capped
witness for which this argument does not apply.

\subsubsection{Reductions of the Single-Level KKT Formulation}
\label{sec:presolve-kkt}

After the reductions of
Section~\ref{sec:presolve-upper-and-lower-level}, we assemble the KKT
formulation~\eqref{eq:mpcc} and presolve it as a whole. Its linear
part is an ordinary LP, so standard LP presolve applies to it,
including the stationarity rows and the bounds on the multipliers.
The complementarity conditions, however, are not part of this LP.
Each residual~$p_i$ is measured from a specific row or variable
bound, which we call its \emph{reference bound}. Presolve alternates two kinds of steps while they make
sufficient progress: linear reductions that must not invalidate any
unresolved complementarity condition (KKT1), and deductions that
resolve complementarity conditions or tighten their members (KKT2
and KKT3). Each resolved condition can enable further linear
reductions, and vice versa.

\paragraph{Linear reductions with complementarity safeguards (KKT1, Classes~A and~C)}
The linear presolver performs fixed-variable elimination, activity
tests, singleton reductions, doubleton substitution, aggregation,
sparsification, and parallel-row and parallel-column detection,
including on the stationarity rows. These reductions preserve the
feasible set of the LP, but not necessarily the meaning of a
complementarity condition. For example, substituting a member by
other variables, or
shifting the reference bound of a residual, can change what
``residual equals zero'' means, even though the LP feasible set is
unchanged. We therefore exclude members of unresolved
complementarity conditions from
substitutions and reference-bound changes. Rows that define a
residual are protected against deletion, against conversion into
variable bounds, and against serving as substitution pivots.

Dual reductions, such as dual fixing, dominated-column fixing, and
dual-implied equality detection, argue from the optimal solutions of
the LP. Since the LP ignores complementarity, its optima need not be
optimal for~\eqref{eq:mpcc}. We therefore disable all dual reductions
while unresolved complementarity conditions remain, with one
exception: lock-based dual
fixing~\parencite[Section~4.4]{AchterbergEtAl:2020Presolve} of a
column that is no member and appears in no row that defines a
residual. Fixing such a column at a finite bound in its lock-free
direction keeps every row feasible, changes no member, and does not
worsen the objective. Hence, an optimal solution is retained, which
makes this exception the only Class~C step of KKT1. Once a
complementarity condition is resolved and the corresponding fixing
has been committed, the protections of its members are lifted.

\paragraph{Multiplier tightening and complementarity implications (KKT2, Class~A)}
Bound propagation over all rows of the current KKT model, performed
on temporary copies of the bounds, yields bounds on residuals and
multipliers that hold at every feasible point. We use them in two
ways. First, finite upper bounds on multipliers are committed to the
model. This applies to the multipliers of unresolved complementarity
conditions, except
when the primal partner is already fixed at its reference bound, and
to the free multipliers of follower equality rows, which are no
members. Second, for a complementarity condition $0\le p\perp q\ge0$
with lower bounds
$\underline p$ and $\underline q$, we use the implications
\begin{equation}
  \label{eq:presolve-pair-implications}
  \underline p>0\ \Longrightarrow\ q=0,\quad
  \underline q>0\ \Longrightarrow\ p=0.
\end{equation}
Setting a multiplier to zero fixes the corresponding dual variable. Setting a residual
to zero turns its row into an equality or fixes the variable at its
reference bound. In either case, the restriction is committed before
the complementarity condition is removed. If a member is already
identically zero, the condition is removed without restricting its
partner. If both lower bounds are
positive, the KKT model, and hence the bilevel problem, is
infeasible. Every committed restriction tightens the bounds of the
remaining model, so the pass is repeated while it makes progress. In
addition, a read-only version of the infeasibility test runs once
before any linear reduction; it can detect infeasibility early but
does not change the model.

\paragraph{Certificate-based release of complementarity conditions (KKT3, Class~C)}
KKT2 resolves a complementarity condition only if one member is zero
at every feasible point. KKT3 also resolves a complementarity
condition if its multiplier~$\lambda$ can be
set to zero without loss: every feasible point of the KKT model must
map to a feasible point with $\lambda=0$, the same objective value,
and all complementarity conditions still satisfied. Fixing $\lambda=0$ then preserves the
optimal value and at least one optimal solution. The construction
combines objective-preserving dual fixing and singleton-column
reconstruction~\parencite{Andersen_Andersen:1995,AchterbergEtAl:2020Presolve}
with complementarity safeguards; related constraint removal and
multiplier reconstruction appear in complementarity
preprocessing~\parencite{Ferris_Munson:2001}.

We require that $\lambda$ is a continuous column without objective
cost, that zero lies within its bounds, and that it is the multiplier
of exactly one complementarity condition and a member of no other. Setting
$\lambda=0$ changes the activity of every row containing~$\lambda$,
so each such row must remain feasible. Depending on the row, this is
certified in one of three ways.
\begin{enumerate}[label=(\alph*)]
  \item An equality row can absorb the change through a continuous
        column~$h$ without objective cost that is no member and
        appears in no other row. In
        $a_\lambda\lambda+a_hh+r(w)=\beta$, setting $\lambda'=0$ and
        $h'=h+(a_\lambda/a_h)\lambda$ preserves the equality, and
        since $h$ appears in no other row, no other row changes. An
        interval test must certify that $h'$ stays within the bounds
        of~$h$ for all values of the other variables.
  \item A one-sided inequality, written in $\le$ form, remains
        feasible if setting $\lambda=0$ does not increase its
        activity. Alternatively, it is implied by another retained
        row of~$\lambda$ that has the same coefficients on all other
        columns and an at least as strong right-hand side.
  \item If neither applies, the implementation searches for a free,
        continuous column without objective cost that belongs to no
        complementarity condition and whose change along with~$\lambda$ does not increase
        the activity of any affected inequality. All affected rows
        are checked jointly.
\end{enumerate}
In all cases, no other member and no residual may change. Under
these conditions, every feasible point of the KKT model has an image
with $\lambda=0$ and the same objective value, while fixing $\lambda=0$
only restricts the model. The compensating columns may be primal
variables, so the image may have a different~$(x,y)$. The reduction
therefore preserves an optimal solution, but not necessarily every
bilevel-feasible point, which makes it Class~C. The fixing is
recorded as optimality-based, the complementarity condition is
removed, and its former
members are again available to ordinary presolve.

%%%%%%%%%%%%%%%%%%%%%%%%%%%%%%%%%%%%%%%%%%%%%%%%%%%%%%%%%%%%%%%%%%%%%%%%%%%
\subsection{PADM at the Root Node and Within the Tree}
\label{sec:algorithm-heuristics}

\textcite{GeisslerEtAl:2017PADM} introduced the penalty
alternating direction method (PADM) for mixed-integer optimization.
\textcite{KleinertSchmidt:2021PADM} tailored this method to bilevel
optimization. We use their bilevel variant as a heuristic at the
root and at selected nodes of the branch-and-bound tree.

The bilevel PADM does not work on the KKT
reformulation~\eqref{eq:mpcc} but on a reformulation based on strong
duality of the lower level. Let
\begin{equation}
  \label{eq:padm-dual-set}
  \Omega_{\mathrm d}\define\Defset{\eta=(\lambda,\mu^-,\mu^+)}{
    D^\top\lambda+\mu^--\mu^+=d,\;
    \lambda,\mu^-,\mu^+\ge0}
\end{equation}
be the follower's dual feasible set. As before, multipliers of
absent bounds are zero and the corresponding terms are omitted.
For $(x,y)\in\Omega$ and $\eta\in\Omega_{\mathrm d}$, define the
strong-duality gap of the follower
\begin{equation}
  \label{eq:padm-gap}
  \chi_{\mathrm{sd}}(x,y,\eta)\define
    d^\top y-\lambda^\top(b-Cx)
    -(\mu^-)^\top y^-+(\mu^+)^\top y^+,
\end{equation}
\ie, the difference between the follower's primal objective value and
the objective value of~$\eta$ in the follower's dual LP at~$x$.
Stationarity leads to the identity
\begin{equation}
  \label{eq:padm-gap-identity}
  \chi_{\mathrm{sd}}(x,y,\eta)
    =\lambda^\top(Cx+Dy-b)
      +(\mu^-)^\top(y-y^-)+(\mu^+)^\top(y^+-y)\ge0.
\end{equation}
Thus, the gap is zero exactly when all complementarity conditions
hold. By LP duality, $y\in S(x)$ holds if and only if some
$\eta\in\Omega_{\mathrm d}$ closes the gap. The bilevel
problem~\eqref{eq:bilevel-model} is therefore equivalent to
\begin{equation}
  \label{eq:padm-sd-reformulation}
  \min_{x,y,\eta}\quad F(x,y)\quad
  \st\quad (x,y)\in\Omega,\quad
  \eta\in\Omega_{\mathrm d},\quad
  \chi_{\mathrm{sd}}(x,y,\eta)\le0.
\end{equation}
Without the last constraint, the feasible set
of~\eqref{eq:padm-sd-reformulation} is the product of the primal
set~$\Omega$ and the dual set~$\Omega_{\mathrm d}$. The gap
constraint is the only coupling between the two blocks, and all
bilinear products of primal and dual variables lead to
nonlinear terms.
The PADM moves this constraint into the objective. For a penalty
parameter $\rho>0$, it addresses
\begin{equation}
  \label{eq:padm-objective}
  \min_{x,y,\eta}\quad
  \Phi_\rho(x,y,\eta)\define
    F(x,y)+\rho\,\chi_{\mathrm{sd}}(x,y,\eta)
  \quad\st\quad (x,y)\in\Omega,\quad
  \eta\in\Omega_{\mathrm d}
\end{equation}
by alternating between the primal block $(x,y)\in\Omega$ and the dual
block $\eta\in\Omega_{\mathrm d}$. Fixing either block turns
bilinear terms into linear ones, so each step solves an LP over one
of the two sets. If the alternation stalls at a point with a positive
gap, $\rho$ is increased.

As an extension of the method
of~\textcite{KleinertSchmidt:2021PADM}, we additionally restrict the
primal block by an objective cutoff~$\gamma$. We write
$\Omega_\gamma\define\Defset{(x,y)\in\Omega}{F(x,y)\le\gamma}$,
where $\gamma=+\infty$ means that no cutoff is used. Given the current
multipliers~$\eta^k$, one PADM iteration solves the two LPs
\begin{subequations}
  \label{eq:padm-blocks}
  \begin{align}
    (x^{k+1},y^{k+1})
      &\in\argmin_{(x,y)\in\Omega_\gamma}\
        \Phi_\rho(x,y,\eta^k),\label{eq:padm-primal-block}\\
    \eta^{k+1}
      &\in\argmin_{\eta\in\Omega_{\mathrm d}}\
        \chi_{\mathrm{sd}}(x^{k+1},y^{k+1},\eta).
        \label{eq:padm-dual-block}
  \end{align}
\end{subequations}
In the dual block, $F$ and $d^\top y^{k+1}$ are constant and the
factor~$\rho$ does not affect the minimizers, so this step maximizes
the follower's dual objective at the fixed leader decision~$x^{k+1}$.
An iterate is bilevel-feasible once its gap is zero, up to the
tolerance given in Section~\ref{sec:presolve-numerics}. In the
implementation, the block models also contain the applicable presolve
bounds, and every returned candidate is checked in the original KKT
model.

We use the cutoff to search for improving solutions. Given the value
$U$ of a bilevel-feasible solution and an improvement parameter
$\varepsilon>0$, we set
\begin{equation}
  \label{eq:padm-improvement}
  \gamma\define U-\varepsilon\max\{1,|U|\},
\end{equation}
so that every point of~$\Omega_\gamma$ improves on~$U$ by a relative
margin of~$\varepsilon$, or by an absolute margin of~$\varepsilon$
if $|U|<1$. While the original method stops once it has found a
bilevel-feasible point, the cutoff lets PADM continue the search for
better ones: at the root in repeated improvement rounds, and within
the tree with a single cutoff per call.

%%%%%%%%%%%%%%%%%%%%%%%%%%%%%%%%%%%%%%%%%%%%%%%%%%%%%%%%%%%%%%%%%%%%%%%%%%%
\subsubsection{Root-Node Improvement Rounds}

At the root, PADM starts from the primal part $(x^0,y^0)$ of the root
LP solution and first solves the dual block at~$x^0$. The classical
PADM stops at a bilevel-feasible point once the
iteration has settled. Instead, we then start an \emph{improvement
round}. A round starts when the current iterate is bilevel-feasible
and either the block iterates have stabilized or the leader objective
has changed only slightly for a prescribed number of consecutive
iterations. It sets the cutoff~\eqref{eq:padm-improvement}
with~$U=\min\{V, U_{\mathrm{ext}}\}$, where~$V$ is
\revms{the objective value of PADM's best candidate} and
$U_{\mathrm{ext}}$ the incumbent \revms{value} supplied by the
branch-and-bound search, and with
$\varepsilon=\varepsilon_{\mathrm{root}}$. The penalty parameter and
the iteration and stagnation counters are reset, and the alternation
continues on the restricted primal block. If no round starts, the
penalty parameter is increased when the iterates have stabilized,
which then means that they are not bilevel-feasible, or when the inner
iteration limit is reached. In all other cases, the alternation simply
continues. Throughout, every bilevel-feasible iterate that improves
on the heuristic's best candidate~$\widehat z$ replaces it, and $V$
denotes the leader objective value of~$\widehat z$, with $V=+\infty$
as long as no candidate has been found.
Algorithm~\ref{alg:padm-root} summarizes the procedure. The value
of $\varepsilon_{\mathrm{root}}$ and the tests for stabilization and
small objective changes are given in
Section~\ref{sec:presolve-numerics}.

\begin{algorithm}
  \caption{Root PADM with repeated incumbent-improvement rounds}
  \label{alg:padm-root}
  \small
  \begin{algorithmic}[1]
    \REQUIRE Root LP seed, initial penalty $\rho_0>0$, improvement
      parameter $\varepsilon_{\mathrm{root}}>0$, and
      call budget.
    \REQUIRE External incumbent value $U_{\mathrm{ext}}$ (or
      $+\infty$) and any supplied cutoff $\gamma$.
    \STATE Initialize $\eta$ by solving the dual block at the primal
      seed's leader decision.
    \STATE If initialization fails, return no candidate.
    \STATE Set $\rho\gets\rho_0$, $V\gets+\infty$,
      $\widehat z\gets\emptyset$, and reset the iteration counters.
    \WHILE{the call's stopping criteria are not met}
      \STATE Solve the primal block~\eqref{eq:padm-primal-block};
        on failure, \textbf{stop the call}.
      \STATE Solve the dual block~\eqref{eq:padm-dual-block};
        on failure, \textbf{stop the call}.
      \STATE Evaluate the gap, leader objective, and iterate changes;
        update the counters.
      \IF{the iterate passes PADM's feasibility test and $F(x,y)<V$}
        \STATE Save $\widehat z\gets(x,y,\eta)$ and $V\gets F(x,y)$.
      \ENDIF
      \IF{the iterate is feasible and the round-trigger test holds}
        \STATE Set $U_{\mathrm{cut}}\gets\min\{V,U_{\mathrm{ext}}\}$.
        \STATE Update $\gamma$ using~\eqref{eq:padm-improvement}
          with $U=U_{\mathrm{cut}}$ and $\varepsilon=\varepsilon_{\mathrm{root}}$.
        \STATE Reset $\rho\gets\rho_0$ and the inner-iteration and
          stagnation counters.
      \ELSIF{the iterates have stabilized or the inner-iteration
        limit is reached}
        \STATE Increase $\rho$ according to the penalty-update policy
          and reset the inner counter.
      \ENDIF
    \ENDWHILE
    \RETURN The saved candidate $\widehat z$, if available, for
      the search's full acceptance checks.
  \end{algorithmic}
\end{algorithm}

Since improvement rounds restart the search after each success, a
root call does not stop at a bilevel-feasible point. It stops when
one of the following occurs: the iteration limit or the time budget
of the call is reached; the penalty parameter exceeds its maximum or
no longer changes the iterates; or a block LP becomes infeasible.
The latter happens once no point of~$\Omega$ satisfies the current
cutoff. Since every bilevel-feasible point lies
in~$\Omega$, the value~$U$ that defines the cutoff is then optimal up
to the margin of~\eqref{eq:padm-improvement}; the implementation reports
this but does not pass the bound to the search. In all cases, the call
returns its best candidate, which is accepted as incumbent only after the
branch-and-bound search has applied the full KKT checks of
Section~\ref{sec:implementation-validation}.

%%%%%%%%%%%%%%%%%%%%%%%%%%%%%%%%%%%%%%%%%%%%%%%%%%%%%%%%%%%%%%%%%%%%%%%%%%%
\subsubsection{Calls Within the Search Tree}

In addition to the root, we call PADM at nodes of the
branch-and-bound tree. The rule counts processed nodes and does not
depend on their depth: after a warm-up of~\SI{5}{\second} of search
time, every $k$th node that is still open after its relaxation has
been solved, \ie, that is about to be branched on, triggers a PADM
call. After two consecutive calls without improvement, we double $k$
up to 6 times. A new incumbent found by PADM resets $k$.
All node calls together may use at most a certain amount of the given
time limit, and after eight consecutive calls without improvement
while an incumbent exists, node calls are switched off for the
remainder of the search.

Node calls do not use a node-local copy of the PADM model. They use
the same block models~\eqref{eq:padm-blocks} as the root, over the
sets~$\Omega$ and~$\Omega_{\mathrm d}$ of the whole problem; the
branching decisions and local bounds of the node are not imposed. The
node only supplies the starting point: PADM starts from the primal
part of the node relaxation solution and, as at the root, first
solves the dual block. Consequently, a returned point can lie outside
the current node and still improve the global incumbent. Conversely,
if PADM fails to find a point, or its cutoff-restricted primal block
is infeasible, this does not show that the node is infeasible. Nodes
are pruned only on the basis of valid relaxation bounds and
feasibility deductions of the search.

If the search has an incumbent, the
cutoff~\eqref{eq:padm-improvement} is set once at the beginning of
the call, with $U$ the incumbent value and
$\varepsilon=\varepsilon_{\mathrm{node}}$; the value
of~$\varepsilon_{\mathrm{node}}$ is given in
Section~\ref{sec:presolve-numerics}. A node call uses a shorter
iteration limit and its share of the node-heuristic budget. It keeps
its best bilevel-feasible candidate but does not start improvement
rounds. Instead, it stops at the first bilevel-feasible iterate at
which the iterates have stabilized or the objective has stagnated,
or at one of the limits of a root call. Node calls start with an
initial penalty parameter that is scaled to the objective coefficients.

%%%%%%%%%%%%%%%%%%%%%%%%%%%%%%%%%%%%%%%%%%%%%%%%%%%%%%%%%%%%%%%%%%%%%%%%%%%
\subsection{Strong-Duality Cuts}
\label{sec:algorithm-sd}

LP strong duality of the lower-level problem also
allows \revms{us} to derive valid inequalities; see
\textcite{KleinertEtAl:2021Gap}. Using~\eqref{eq:padm-gap}, the strong
duality inequality reads
\begin{equation}
  \label{eq:strong-duality}
d^\top y\le\lambda^\top b-\lambda^\top Cx+(\mu^-)^\top y^--(\mu^+)^\top y^+,
\end{equation}
where terms for absent bounds are again omitted.
Weak duality already gives the
reverse inequality for primal-dual feasible follower points,
so~\eqref{eq:strong-duality} enforces equality of the primal and dual
objective values.

Inequality~\eqref{eq:strong-duality} is nonlinear because of the
products $\lambda_r C_rx$. Moving them to the left-hand side and using
$\theta_r\define C_rx$, we write it as
\begin{equation}
  \label{eq:sd-bilinear}
  d^\top y-b^\top\lambda-(\mu^-)^\top y^-+(\mu^+)^\top y^+
    +\sum_{r=1}^{\ell}\lambda_r\theta_r\le0.
\end{equation}
Replacing every product $\lambda_r\theta_r$ by an affine function that
does not exceed it on the feasible set yields a valid linear
inequality. We use four such lower estimators. With bounds
$\underline\lambda_r\le\lambda_r\le\overline\lambda_r$ and
$\underline\theta_r\le\theta_r\le\overline\theta_r$, the McCormick
envelope of $\lambda_r\theta_r$ supplies
\begin{subequations}
  \label{eq:sd-mccormick}
  \begin{align}
    L_r^{(1)}(x,\lambda_r)
      &\define\underline\lambda_r\theta_r
        +\underline\theta_r\lambda_r
        -\underline\lambda_r\underline\theta_r,
        \label{eq:sd-mccormick-lower}\\
    L_r^{(2)}(x,\lambda_r)
      &\define\overline\lambda_r\theta_r
        +\overline\theta_r\lambda_r
        -\overline\lambda_r\overline\theta_r.
        \label{eq:sd-mccormick-upper}
  \end{align}
\end{subequations}
Moreover, complementarity $\lambda_r(C_rx+D_ry-b_r)=0$ gives
$\lambda_r\theta_r=\lambda_r(b_r-v_r)$ with $v_r\define D_ry$ at
every KKT point. With bounds
$\underline v_r\le v_r\le\overline v_r$, the McCormick envelope of
$\lambda_rv_r$ then supplies the lower estimators
\begin{subequations}
  \label{eq:sd-mccormick-compl}
  \begin{align}
    L_r^{(3)}(y,\lambda_r)
      &\define(b_r-\underline v_r)\lambda_r
        -\overline\lambda_rv_r
        +\overline\lambda_r\underline v_r,\\
    L_r^{(4)}(y,\lambda_r)
      &\define(b_r-\overline v_r)\lambda_r
        -\underline\lambda_rv_r
        +\underline\lambda_r\overline v_r.
  \end{align}
\end{subequations}
Each estimator requires the corresponding bounds to be finite.

Note that we do not mix estimators of different types in one inequality.
For each $k\in\{1,2,3,4\}$, replacing every product
in~\eqref{eq:sd-bilinear} by $L_r^{(k)}$ gives the linear inequality
\begin{equation}
  \label{eq:sd-linear-cut}
  d^\top y-b^\top\lambda-(\mu^-)^\top y^-
    +(\mu^+)^\top y^+
    +\sum_{r=1}^{\ell}L_r^{(k)}\le0,
\end{equation}
which is valid for all KKT points within the bounds used. It can
only be formed if $L_r^{(k)}$ is available for every
product~$r$, \ie, if every required bound exists.
A single missing bound therefore prevents a full valid inequality
from being generated.
We generate these inequalities at the root after presolve, so that
the estimators can use the tightened variable bounds. Note that we do
not solve additional optimization-based bound tightening LPs as done
in \textcite{KleinertEtAl:2021Gap}.
Products in which one factor is fixed after presolve are linear; they
are moved to the linear part and need no estimator. We then add
inequality~\eqref{eq:sd-linear-cut} as a permanent row for each~$k$
for which it can be formed. How the strong-duality condition is
carried through presolve is described in
Section~\ref{sec:root-inequality-extension}.

%%% Local Variables:
%%% mode: latex
%%% TeX-master: "beers_preprint"
%%% End:

\section{The \Beers{} implementation}
\label{sec:implementation}

We implemented \Beers{} as a fork of
\HiGHS~\parencite{HuangfuHall:2018,HiGHS:2024}.
As already mentioned, we used coding agents to
write the code for the \Beers{}-specific additions and modifications
to \HiGHS{}.
This section describes \Beers{} version~0.5.3 (tag
\texttt{beers-v0.5.3}), which is based on \HiGHS{}~1.15.1 (upstream
commit \texttt{04024d701}).
A bilevel layer constructs the KKT model and coordinates the
bilevel-specific branching, presolve, heuristics, and cuts described
in Section~\ref{sec:algorithm}, while \HiGHS{} supplies the tree
search, the LP solver, and the linear presolve. The code is
open source and available at \url{https://github.com/thkleinert/beers};
documentation and further information are available at
\url{https://beers-solver.com}.

The bilevel model handling is concentrated in a dedicated layer, the
directory \path{beers/}.
It reads the instance, performs the upper- and lower-level presolve of
Section~\ref{sec:presolve-upper-and-lower-level}, builds the KKT model,
and registers its complementarity conditions. It also contains PADM,
the heuristic interface, the branching policies, and the construction
of the strong-duality cuts. Some parts, however, have to touch the
\HiGHS{} core in \path{highs/}: the model stores the complementarity
conditions, presolve carries them through its reductions with the
safeguards and deductions of Section~\ref{sec:presolve-kkt}, the tree
search branches on them, and candidate acceptance checks them.

From the \HiGHS{} MIP solver, the search uses the LP solver, the
linear presolve reductions of Section~\ref{sec:presolve-kkt}, and the
generic infrastructure of the tree search, such as bound propagation
and the management and selection of open nodes; see
also Section~\ref{sec:complementarity-branching} for the search
order. Beyond this, the search uses none of the MIP-specific
techniques of \HiGHS{}. When complementarity conditions are present,
the primal heuristics of \HiGHS{} are switched off, since they cannot
produce points that satisfy these conditions. Its generic cut
separators, including implied-bound and clique separation, target
integrality structure and are not used either. Symmetry handling and
conflict analysis are off because they do not account for the
complementarity conditions and restarts are turned off as the
respective rules that decide about restarting are related to integer
variables.

A major design goal of \Beers{} is extensibility. Users can add custom
branching rules and heuristics through dedicated interfaces. We also
separate the evaluation of node relaxations and the solution of LPs
from the search, which provides extension points for alternative
relaxation methods and LP solvers. In this paper, we describe their
use with the \HiGHS{} LP solver. Traditionally, we would accompany
this discussion with code snippets and examples. However, with
today's coding agents, we instead direct readers and their agents to
the implementation, documentation, and examples in the source
repository.

Building \Beers{} requires a compiler with \textsf{C++17} support and
\textsf{CMake} (version~3.15 or later); the build produces the
\texttt{beers} executable. The executable reads an \textsf{MPS} model
together with an \textsf{AUX} file specifying the follower variables,
constraints, and objective; compressed \textsf{MPS} input is supported
when the build includes \textsf{ZLIB}.
See~\textcite[Section~4.1]{ThueraufEtAl:2026BOBILib} for a detailed
discussion of the \textsf{MPS}-\textsf{AUX} file format.

%%%%%%%%%%%%%%%%%%%%%%%%%%%%%%%%%%%%%%%%%%%%%%%%%%%%%%%%%%%%%%%%%%%%%%%%%%%
\subsection{Branching Policy Interface}

A branching policy decides which violated complementarity condition the search
branches on. Given a node, the unfixed complementarity conditions that are
violated at the node relaxation solution form the \revms{candidate} set. Those
candidates are passed to the policy together with the values of their members,
their local bounds, and available scores such as pseudocosts. The policy only
returns the index of one candidate. The search then checks the selection and
creates the two child nodes $(\mathcal P\cup\{i\},\mathcal D)$ and $(\mathcal
P,\mathcal D\cup\{i\})$ of Section~\ref{sec:complementarity-branching}. If the
policy selects no valid candidate, the search branches on the candidate with the
largest product $p_iq_i$ of its members. Hence, a new selection rule can be
added without implementing bound changes or the creation of child nodes, and an
erroneous policy cannot make the search skip a violated condition.

Policies implement the abstract class
\texttt{ComplementarityBranchingPolicy}, are registered under a name,
and are selected through the option
\texttt{mip\_\allowbreak complementarity\_\allowbreak
  branching\_\allowbreak policy}; the interface and the
registry are declared in \path{beers/mip/HighsComplementarityBranching.h}.
Unless stated otherwise, we use the built-in maximum-product rule,
which selects the candidate with the largest product~$p_iq_i$.

%%%%%%%%%%%%%%%%%%%%%%%%%%%%%%%%%%%%%%%%%%%%%%%%%%%%%%%%%%%%%%%%%%%%%%%%%%%
\subsection{Heuristic Interface}

User-defined primal heuristics can be added through the \textsf{C++} interface
without modifying the search. A heuristic derives from
\texttt{BilevelHeuristic}, which is declared in
\path{beers/core/bilevel_heuristic.h}, and is registered through the
solver's \texttt{add\_heuristic} method before solving. Its
\texttt{schedule()} method specifies when it runs. At the root, it can
run before or after the built-in root heuristics, after root
separation rounds, and during a second root pass. Within the tree,
the schedule specifies a call frequency, counted in published node
relaxation solutions, a minimum depth, and an optional backoff: the
interval between calls doubles after every two consecutive calls
without an accepted improvement, at most six times, \ie, up to
64~times the original interval. An accepted improvement restores the
original frequency. Node calls start only
after a short warm-up of the search. Each call has its own time
limit, by default a share of the branch-and-bound time limit, and
node calls additionally draw on a common budget. A heuristic can
query its remaining time and whether it should stop.

Each call receives a read-only context. It contains the bilevel
instance, the layout of the KKT variables, the current relaxation
solution, the global variable bounds after presolve, and the remaining
budget. Since many heuristics generate leader decisions only, the
context also provides the routine \texttt{follower\_response(x)}. It
first moves each component of~$x$ that violates its bounds to the
nearest bound. Then, it solves the
follower LP for this fixed leader decision and returns the leader
vector used, an optimal response $y\in S(x)$, and its KKT
multipliers, or reports a failure if no response is found within the
budget. The response is an arbitrary optimal point of the follower
LP; the routine does not select the response that is best for the
leader.

A heuristic submits candidates in one of three forms: a full KKT
vector, a primal point $(x,y)$, or a leader decision~$x$. For a
primal point, the solver tries to complete it by a KKT certificate;
for a leader decision, it computes a follower response first. Every
candidate then undergoes the checks of
Section~\ref{sec:implementation-validation} before it can become the
incumbent. At the root, submissions are collected during the call and
checked afterward, best first, until one is accepted. The tree search
invokes the heuristics through a hook, while the bilevel layer owns
their logic. In this way, a new heuristic reuses the existing search
and the existing acceptance checks.

%%%%%%%%%%%%%%%%%%%%%%%%%%%%%%%%%%%%%%%%%%%%%%%%%%%%%%%%%%%%%%%%%%%%%%%%%%%
\subsection{Node Relaxation and LP Solver Interfaces}
\label{sec:node-relaxation-interface}

To prune a node, the search needs a valid lower bound or a proof of
infeasibility; to improve the incumbent, it only needs a candidate
point. The node-relaxation interface \texttt{NodeRelaxation}, declared
in \path{beers/node/node_relaxation.h}, therefore reports these
separately. It receives the node's current row and variable bounds
and its objective cutoff. It returns a solve status, a candidate point
if available, and a lower bound together with an indication of
whether this bound is valid. It also reports whether the candidate
attains the bound, and it manages warm-start information, such as
simplex bases, for subsequent node solves. Alternative implementations are registered
and selected by name, through the option
\texttt{bilevel\_node\_relaxation}, without replacing node management,
complementarity branching, or incumbent acceptance. The interface
applies to the nodes below the root; root processing, including the
root LP, cuts, and root heuristics, does not use it.

The default implementation solves the node
relaxation~\eqref{eq:bnb-node-relaxation} as an LP through
\texttt{HighsLpRelaxation}, which keeps an ordinary \HiGHS{} solver
object. Like every \HiGHS{} solver object in \Beers{}, including those
for the root LP, cuts, and heuristics, this object reaches its simplex
method only through the abstract class \texttt{BeersSimplexSolver},
declared in \path{highs/lp_data/BeersSimplexSolver.h}. Its contract
covers solves and warm re-solves, changes to the model, and the
handling of simplex bases. The option
\texttt{bilevel\_simplex\_solver} selects the implementation for all
solver objects at once. In this paper, all LPs are solved by the
built-in \HiGHS{} simplex method, which implements this interface.
Adding another LP solver requires implementing
\texttt{BeersSimplexSolver} and registering it through
\texttt{setBeersSimplexFactory}. Replacing the LP solver therefore
changes how every LP is solved, at the root and below it, whereas
replacing \texttt{NodeRelaxation} changes only how the search obtains
a node's candidate and bound below the root. %Neither requires
%changes to the branch-and-bound search itself.

A node solve may end without an
optimality or infeasibility verdict, for example because of numerical
difficulties such as ill-conditioned bases or because an iteration
limit is reached. Such a node keeps its inherited bound. If a
complementarity condition is violated at the last LP iterate, the
search branches on it. Otherwise, the node LP is rebuilt without cuts
and solved from scratch with LP presolve, first with the dual simplex
method, then with the primal simplex method, and finally with the
interior-point method. If these solves also fail, the search branches
on an unfixed condition, and the two children inherit
the node's bound. Only a leaf node, where all complementarity
conditions are fixed, is closed without a verdict. Its bound is kept
in the global bound~\eqref{eq:bnb-global-bound}, so the reported bound
remains valid. In the worst case, the gap cannot be closed, and the solver
reports an unknown status instead of optimality.

%%%%%%%%%%%%%%%%%%%%%%%%%%%%%%%%%%%%%%%%%%%%%%%%%%%%%%%%%%%%%%%%%%%%%%%%%%%
\subsection{Strong-Duality Cuts and Presolve}
\label{sec:root-inequality-extension}

The strong-duality cuts~\eqref{eq:sd-linear-cut} of
Section~\ref{sec:algorithm-sd} are formed after presolve, but the
condition they are derived from, \eqref{eq:sd-bilinear}, is not a
linear row of the KKT model. Presolve can therefore not transform it
like the other rows. Instead, the bilevel layer records the linear
part of~\eqref{eq:sd-bilinear} and the two factors of each product
$\lambda_r\theta_r$ as annotations of the KKT model before presolve
(\path{beers/core/kkt_reformulation.cpp}). Presolve maps these
annotations through its reductions, so that they refer to the
presolved variables (\texttt{remapSdTemplate} in
\path{highs/mip/HighsMipSolverData.cpp}). After presolve, products with
a constant factor are moved to the linear part, and the
inequalities~\eqref{eq:sd-linear-cut} are formed for every estimator
family whose bounds are available
(\texttt{addSdRootAggregateModelRows} in
\path{beers/mip/HighsSdRootAggregate.cpp}). In our configuration, these
family rows are the only strong-duality inequalities.

The rows are appended to the presolved model and registered with postsolve, and
the row propagation of the search is updated to include them. They then remain
in the model as permanent rows throughout the tree. Their validity therefore
rests on globally valid bounds and not on the local bounds of a node. The same
mechanism can serve as a template for other root inequalities that need bounds
available only after presolve. Note, however, that \Beers{} does not yet provide
a general interface for user-defined cuts.

%%%%%%%%%%%%%%%%%%%%%%%%%%%%%%%%%%%%%%%%%%%%%%%%%%%%%%%%%%%%%%%%%%%%%%%%%%%
\subsection{Numerical Checks and Validation}
\label{sec:implementation-validation}

Every point that is to become the incumbent, whether it comes from a
node relaxation, a repair step, or a heuristic, is checked by the
solver itself. The check covers feasibility for the KKT relaxation,
\ie, all linear constraints and bounds of the KKT model including
stationarity and multiplier signs, as well as all complementarity
conditions. Together, these certify bilevel feasibility up to the
tolerance described below. Without this check, an invalid incumbent
could cause the search to prune nodes that contain better
bilevel-feasible solutions.

In floating-point arithmetic, the disjunction $p_i=0$ or $q_i=0$
of~\eqref{eq:bnb-complementarity-disjunction} needs a precise
interpretation. Let $\delta_{\mathrm{feas}}>0$ be the feasibility tolerance, which is
also used for the linear constraints and variable bounds. We accept
$q_i=0$ if $|q_i|\le\delta_{\mathrm{feas}}$, and $p_i=0$ if the row activity or variable
value~$v$ lies within~$\delta_{\mathrm{feas}}$ of the reference bound~$\beta$, \ie,
$\beta-\delta_{\mathrm{feas}}\le v\le\beta+\delta_{\mathrm{feas}}$. This is the same test as for ordinary
bound feasibility. A complementarity condition holds if either test
passes. We deliberately do not test the product $|p_iq_i|$, since
this would couple the scales of the two members: a large multiplier
could turn an acceptable small residual into a large product.

These tests are applied at three points. During the search, they are
evaluated in the presolved model. Before a candidate is accepted as
the new incumbent, it is mapped back and checked again in the KKT model passed
to \HiGHS{}, \ie, before \HiGHS{} presolve. Finally, the returned
solution is checked once more after postsolve, with row activities
recomputed in extended precision. These checks guard against
complementarity lost during presolve, the remapping of
complementarity conditions, or postsolve. If the final check fails or
cannot be evaluated, the solver reports \textit{numerical trouble}.

A candidate that fails the acceptance check is not discarded
immediately. The solver first tries to repair it: for each
complementarity condition, it fixes the member that is closer to zero
at the candidate, solves an LP over the KKT model passed to \HiGHS{}
with these fixings, and checks the resulting point again.

A special case arises at nodes whose relaxation solution satisfies
all complementarity conditions in the presolved model, \ie, in
outcome~(iii) of Section~\ref{sec:complementarity-branching}. The
search regards such a point as bilevel-feasible, offers it as a
candidate, and would close the node. The acceptance check, however,
is carried out in the original model. Since presolve transforms the
model, for example by scaling its rows and columns, a residual or
multiplier that lies within~$\delta_{\mathrm{feas}}$ of zero in the presolved model can
exceed~$\delta_{\mathrm{feas}}$ after the point has been mapped back. The point is then
rejected, possibly even after the repair, and closing the node would
discard all feasible points below it. Such a node is therefore not
closed. Its relaxation is first re-solved once
with a tighter tolerance. If the new point is rejected again, the
search branches on the complementarity conditions that the point
violates in the original model; a branching decision fixes a member
exactly, which no tolerance can undo. Only if the point violates no
complementarity condition in the original model is the node closed as
before.

All of these are numerical feasibility checks and do not constitute a
certification in exact arithmetic. The values of~$\delta_{\mathrm{feas}}$ and of the
other parameters used in our computations are given in
Section~\ref{sec:presolve-numerics}.

%
%%% Local Variables:
%%% mode: latex
%%% TeX-master: "beers_preprint"
%%% End:

\section{Numerical Results}
\label{sec:numerical-results}

In this section, we present a computational comparison of
\Beers{} with a ready-to-use SOS1 reformulation solved by \Gurobi{}.
We first describe the computational setup and the test bed, before
comparing solved instance counts and running times.

\subsection{Computational Setup and Test Bed}
\label{sec:numerical-setup}

All experiments were carried out on a high performance computing cluster, using
\textsf{AMD EPYC 9135} compute nodes and one solver thread per run. We used
\Beers{} version~0.5.2 (commit \texttt{6b2f9963e}), which is based on
\HiGHS{}~1.15.1, compiled with \textsf{Clang}~22.1.8 in Release mode.
%The solver was run with the \texttt{literature} preset and the in-tree \HiGHS{} LP backend.
Each instance was given a time limit of \SI{3600}{\second}, which includes
instance loading, model preparation, preprocessing, and solving.

Our test bed consists of all 2654 instances in the \Bobilib{} collection
available online; see~\textcite{ThueraufEtAl:2026BOBILib} and
\url{https://bobilib.org}. To obtain LP-LP bilevel problems, we relax the
integrality restrictions at both levels. Thus, the source classes called mixed
integer and pure integer below describe the original instances, rather than the
problems solved in this study. The collection covers eight problem classes,
including several interdiction models and \textsf{MIPLIB}-derived instances.
Table~\ref{tab:lungo-test-bed} gives the composition and size ranges.
\begin{table}
  \centering
  \caption{Composition of the complete test bed by original \Bobilib{}
    problem class. Variable and constraint counts are totals over
    both levels, as recorded before bilevel presolve; constraints
    exclude variable bounds. All integrality restrictions are relaxed.}
  \label{tab:lungo-test-bed}
  \small
  \setlength{\tabcolsep}{4pt}
  \begin{tabular}{lrrr}
    \toprule
    Source class & Number & Variables & Constraints \\
    \midrule
    Assignment interdiction & 24 & 50 & 46 \\
    Clique interdiction & 220 & 27--3246 & 29--3364 \\
    Generalized interdiction & 90 & 80--100 & 50--70 \\
    Knapsack interdiction & 599 & 20--1000 & 12--502 \\
    Multidimensional knapsack interdiction & 954 & 20--1000 & 20--530 \\
    Network interdiction & 72 & 66--237 & 42--975 \\
    Mixed integer & 336 & 20--799616 & 8--961170 \\
    Pure integer & 359 & 2--1429098 & 3--169576 \\
    \midrule
    Total & 2654 & & \\
    \bottomrule
  \end{tabular}
\end{table}

\subsection{Numerical Tolerances and Other Parameters}
\label{sec:presolve-numerics}

Throughout the numerical study, \Beers{} uses the feasibility tolerance
$\delta_{\mathrm{feas}}=10^{-6}$ for KKT incumbent acceptance and complementarity checks; see
Section~\ref{sec:implementation-validation}. The
branch-and-bound LP relaxations use primal and dual feasibility tolerances of
$10^{-6}$ and $10^{-7}$, respectively; the default primal tolerance for
standalone \HiGHS{} LP solves is $10^{-7}$. The relative and absolute optimality
gap tolerances are $10^{-4}$ and $10^{-6}$, respectively.

SOS1--\Gurobi{} uses \Gurobi{} version~13.0.3 with default solver
parameters, except for
the time limit and thread count. Its primal and dual feasibility tolerances are
$10^{-6}$; its SOS1 zero threshold is the integrality feasibility tolerance
$10^{-5}$. The relative and absolute MIP gap tolerances are $10^{-4}$ and
$10^{-10}$.

For PADM, we use $\varepsilon_{\mathrm{root}}=10^{-2}$ for the
repeated incumbent-improvement rounds at the root and
$\varepsilon_{\mathrm{node}}=10^{-4}$ for the initial cutoff at a
node with an incumbent; see~\eqref{eq:padm-improvement}.
The stabilization tolerance is $10^{-6}$ for changes in the block
variables. The objective-stagnation tolerance is $10^{-4}$, applied
relatively unless the preceding objective has absolute value at
most $10^{-6}$, in which case it is applied absolutely.
PADM's local feasibility test requires the absolute primal-dual
gap of the follower to be at most $10^{-8}$ times the absolute
follower objective value. If that objective has absolute value at
most $10^{-6}$, the absolute gap threshold is $10^{-8}$ instead.
%This test uses the PADM block models, including their presolve
%bounds. A candidate must also pass the original-model KKT checks
%of Section~\ref{sec:implementation-validation} before becoming an
%incumbent. All remaining PADM settings are those of the
%\texttt{literature} preset in the recorded solver version.

\subsection{Comparison with the SOS1 Approach}
\label{sec:numerical-sos1}

As a literature benchmark, we use the classic SOS1 approach
based on the follower's KKT conditions, as discussed by
\textcite{Kleinert_Schmidt:2023}.
The follower's KKT complementarity conditions are modeled as
special ordered sets of type~1 and solved by \Gurobi{}~13.0.3,
using its standard SOS1 handling without a dedicated
complementarity branching callback.
The standalone implementation includes lower-level variable bounds
in the KKT system and uses free multipliers for equalities.
It adds neither explicit strong-duality strengthening inequalities
nor PADM starts, and imposes no user-chosen big-$M$ constants.
The comparison therefore measures \Beers{} with best-practices from
the literature implemented against this direct KKT--SOS1
implementation.

In what follows, we count a run as solved only if it reports optimality within
\SI{3600}{\second} and is not contradicted by the correctness checks. We note
that two SOS1--\Gurobi{} optimality claims, on \texttt{mas74\_50\_50} and
\texttt{mas76\_50\_50}, are rejected: both LP-LP instances are analytically
infeasible, consistently with the \Beers{} reports.
%
%The follower's optimum forces more binary-relaxation variables to one than the
%leader's budget permits. The numerical SOS1 solutions instead admit nonzero
%slack--multiplier pairs whose multipliers fall just below the integrality
%feasibility tolerance.
We retain both instances in the full test bed and count these \Gurobi{} runs as
unsuccessful.

For the 1546 instances with accepted optimality reports from both
approaches, the objective values agree within the tolerance
$10^{-5}+10^{-4}\max\{|a|,|b|\}$ for reported values $a$ and $b$. Thus, apart
from the two rejected reports, there is no conflicting optimal/infeasible
classification and no reported primal bound that improves on the other
approach's dual bound beyond this tolerance.%, taking the original objective sense into account.

Table~\ref{tab:lungo-comparison} compares the termination statuses of
the two approaches on the complete test bed.
\begin{table}
  \centering
  \caption{Termination counts on all 2654 instances with a
    \SI{3600}{\second} time limit.}
  \label{tab:lungo-comparison}
  \small
  \setlength{\tabcolsep}{4pt}
  \begin{tabular}{lrrrr}
    \toprule
    Approach & Optimal & Infeasible$\hphantom{^*}$ & Time Limit & Rejected \\
    \midrule
    \Beers{} & 2222 & 85$\hphantom{^*}$ & 347 & 0 \\
    SOS1--\Gurobi{} & 1573 & 81$^*$ & 998 & 2 \\
    \bottomrule
  \end{tabular}

  \emph{\footnotesize$^*$ The count includes eight \textsf{Gurobi}
    reports as ``infeasible or unbounded''.}
\end{table}
The table shows that \Beers{} solves 2222 instances compared with 1573 for
SOS1--\Gurobi{}, which is a gain of 649 instances. These counts correspond to
\SI{83.7}{\percent} and \SI{59.3}{\percent} of the complete collection. More
precisely, 676 instances are solved only by \Beers{} and 27 only by
SOS1--\Gurobi{}; neither solves the remaining 405. Here, ``solved'' refers to
accepted optimality reports; infeasibility outcomes are counted separately.
\Beers{} reaches the time limit on 347 instances, whereas SOS1--\Gurobi{}
reaches it on 998.
Finally, for SOS1--\Gurobi{}, we group eight reports of ``infeasible or
unbounded'' with the 73 infeasibility reports, giving 81 in the infeasible
column in total. \Beers{} reports infeasibility on all eight, but the \Gurobi{}
status itself does not distinguish infeasibility from unboundedness.

We denote by $\mathcal{I}_{\mathrm{\geq1}}$ the 1173 instances that at least one
approach solves to optimality, after excluding the 1076 instances that both
solve in less than one second. The 405 instances solved by neither approach do
not enter this timing subset. This selection avoids a comparison dominated by
jointly trivial solves, without excluding any success by at least one method
(except those solved in less than one second by both methods).
For an instance set $\mathcal{J}$, the shifted geometric mean of running times
with a shift of ten seconds reads
\begin{equation}
  \label{eq:numerical-sgm}
  \SGM_{10}(\mathcal{J},s)
  = \exp\left(\frac{1}{|\mathcal{J}|}
      \sum_{i\in\mathcal{J}}\log(t_{i,s}+10)\right)-10.
\end{equation}
Here, $t_{i,s}$ is the reported running time if approach $s$ solves instance $i
\in \mathcal{J}$ and the time limit of 3600 seconds otherwise.
Table~\ref{tab:lungo-runtimes} reports this measure on
$\mathcal{I}_{\mathrm{\geq1}}$ and on its subset of 470 instances solved by
both approaches.
\begin{table}
  \centering
  \caption{Shifted geometric mean running times with a shift of ten
    seconds. Both subsets exclude instances solved in less than one
    second by both approaches. In the 1173-instance timing subset,
    unsuccessful runs are charged 3600 seconds; all runs in the
    470-instance common-solved subset are successful. Factors divide
    each shifted mean by that of \Beers{} on the same subset and are
    computed before rounding.}
  \label{tab:lungo-runtimes}
  \small
  \setlength{\tabcolsep}{6pt}
  \begin{tabular}{lrrrr}
    \toprule
    & \multicolumn{2}{c}{Timing subset (1173)}
    & \multicolumn{2}{c}{Common-solved subset (470)} \\
    \cmidrule(lr){2-3}\cmidrule(lr){4-5}
    Approach & $\SGM_{10}$ (s) & Factor & $\SGM_{10}$ (s) & Factor \\
    \midrule
    \Beers{} & 8.05 & 1.00 & 3.58 & 1.00 \\
    SOS1--\Gurobi{} & 469.29 & 58.29 & 19.34 & 5.41 \\
    \bottomrule
  \end{tabular}
\end{table}
On $\mathcal{I}_{\mathrm{\geq1}}$, the shifted geometric mean decreases
from \SI{469.29}{\second} for SOS1--\Gurobi{} to \SI{8.05}{\second} for
\Beers{}, a ratio of 58.29. This ratio combines running-time differences
with the larger number of unsuccessful SOS1 runs charged at the time
limit. On the 470 instances solved by both approaches, the shifted
geometric means are \SI{3.58}{\second} for \Beers{} and
\SI{19.34}{\second} for SOS1--\Gurobi{}, a ratio of 5.41. Thus, the timing
advantage persists when restricting attention to common successful runs,
although it is less pronounced.

\begin{figure}
  \centering
  \includegraphics{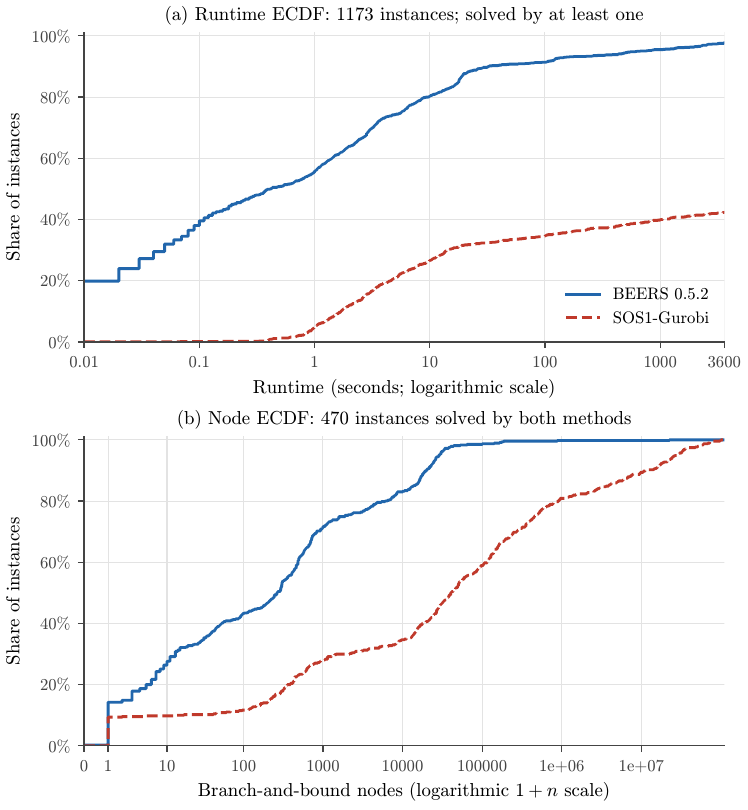}
  \caption{(a) Log-scaled runtime ECDF on the 1173 instances in
    $\mathcal{I}_{\ge 1}$, including unsuccessful runs in the denominator.
    (b) Log-scaled node-count ECDF on the 470 instances in this subset
    solved by both approaches.}
  \label{fig:lungo-performance-profile}
\end{figure}

We further compare running times using an empirical cumulative
distribution function (ECDF) on the same set
$\mathcal{I}_{\mathrm{\geq1}}$. At each time, the curve gives the share of
these 1173 instances solved to optimality within that time. Unsuccessful
runs remain in the denominator and do not contribute to the curve.
Figure~\ref{fig:lungo-performance-profile}(a) uses a logarithmic horizontal
axis ending at \SI{3600}{\second}. Runtimes below \SI{0.01}{\second} are
displayed at \SI{0.01}{\second}, consistent with the printed precision of
the \Beers{} clock.

The runtime ECDF of \Beers{} lies above that of SOS1--\Gurobi{},
reaching a solved share of \SI{97.7}{\percent} compared with
\SI{42.4}{\percent} at \SI{3600}{\second}. We recall, however, that these
shares refer to the filtered timing subset, and not the complete
collection. For a complete overview of the runtime over all \Bobilib{}
instances, see Appendix~\ref{sec:full-library-runtime-ecdf}.

Figure~\ref{fig:lungo-performance-profile}(b) compares tree sizes on those
instances that are solved by both approaches, and that belong to
$\mathcal{I}_{\ge 1}$. The median node counts are 265 for \Beers{} and
40594 for SOS1--\Gurobi{}.
The node-count distribution clearly favors \Beers{} over SOS1--\Gurobi{},
consistently with its runtime distribution.

\begin{figure}
  \centering
  \includegraphics{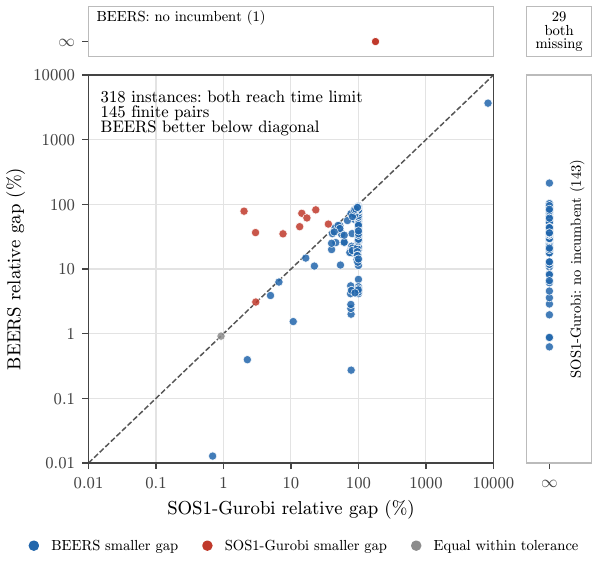}
  \caption{Recomputed exit relative gaps on the 318 instances for which
    both approaches reach the time limit. The central scatter shows the 145 finite pairs on
    logarithmic axes, with gaps in percent; points below the dashed
    equality diagonal favor \Beers{}.
    Blue points favor \Beers{}, red points favor SOS1--\Gurobi{},
    and gray points are equal within 0.01 percentage points.
    The right infinity margin contains the 143 cases with an
    incumbent only from \Beers{}; the top margin contains the one
    case with an incumbent only from SOS1--\Gurobi{}.
    The corner reports the 29 cases without either incumbent.}
  \label{fig:lungo-exit-gaps}
\end{figure}

We now turn to the 318 instances on which both approaches reach the time
limit. This is a subset of the 405 instances solved by neither approach;
infeasibility outcomes do not enter this comparison.
We compare the relative gaps obtained at the time limit in
Figure~\ref{fig:lungo-exit-gaps}.
To obtain comparable gaps, we recomputed them for both approaches using their
reported incumbent bounds $U_{i,s}$ and dual bounds $L_{i,s}$, using the formula
\begin{equation}
  \label{eq:numerical-relative-gap}
  g_{i,s} = \frac{|U_{i,s}-L_{i,s}|}{10^{-10}+|U_{i,s}|}.
\end{equation}
Both approaches report a finite dual bound for every instance
in this subset. If no incumbent is available, we set $g_{i,s}=\infty$.

On the 145 instances with finite gaps from both methods, the median gap is
\SI{33.3}{\percent} for \Beers{} and \SI{96.6}{\percent} for SOS1--\Gurobi{}.
\Beers{} has a smaller gap on 135 instances and SOS1--\Gurobi{} on 9, with one
pair equal within 0.01 percentage points; i.e.,
$|g_{i,\Beers}-g_{i,\mathrm{SOS1}}|\leq10^{-4}$. \Beers{} reports an incumbent
on 288 of the 318 instances, compared with 146 for SOS1--\Gurobi{}. Only
\Beers{} reports an incumbent on 143 instances, only SOS1--\Gurobi{} on one, and
neither on 29.

Overall, these results show that \Beers{} provides a free,
open-source alternative to the commercial SOS1 implementation
considered here as a benchmark. It solves more instances on the complete
collection, has lower aggregate running times on the common-solved
subset, and more often finds incumbents with smaller reported gaps
on the double-timeout subset.
The 27 instances solved only by SOS1--\Gurobi{} also show that
neither approach dominates instance by instance.

%
%%% Local Variables:
%%% mode: latex
%%% TeX-master: "beers_preprint"
%%% End:

\section{Conclusion}
\label{sec:conclusion}

We presented \Beers{}, an open-source solver and extensible research
framework for optimistic LP-LP bilevel optimization. Building on
\HiGHS{}, it combines complementarity-based branch-and-bound,
bilevel-tailored presolve, PADM heuristics, and strong-duality
inequalities without requiring user-supplied big-$M$ constants.
Its interfaces allow researchers to investigate alternative
branching rules, heuristics, node relaxations, and LP solvers.

On the LP-LP relaxations of all 2654 \Bobilib{} instances, \Beers{}
solves 2222 instances within one hour, compared with 1573 for the
SOS1--\Gurobi{} baseline, and has lower aggregate running times
on common solves.
Future work will include the study of further bilevel-specific heuristics,
branching rules, and node selection strategies within this framework.
%
%%% Local Variables:
%%% mode: latex
%%% TeX-master: "beers_preprint"
%%% End:

\section*{Acknowledgements}

The second and third \revms{authors} acknowledge the support from the Fondation
Mathématique Jacques Hadamard in the program Gaspard Monge in
Optimization and Operations Research.

%
%%% Local Variables:
%%% mode: latex
%%% TeX-master: "beers_preprint"
%%% End:

%\input{use-of-ai}

\appendix
\section{ECDF of Runtime over the complete \textsf{BOBILib} collection}
\label{sec:full-library-runtime-ecdf}

\begin{figure}[htbp]
  \centering
  \includegraphics{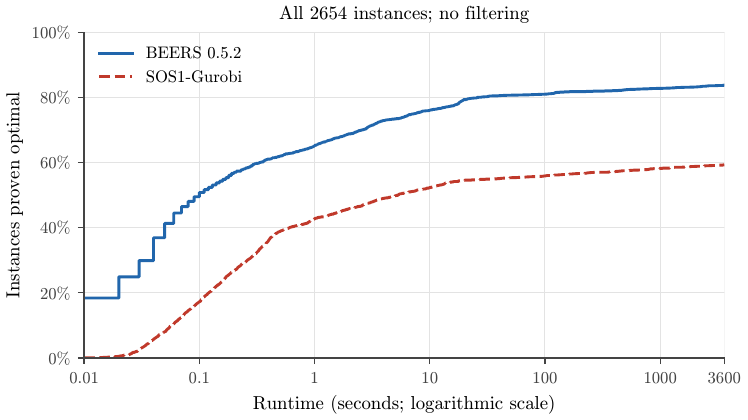}
  \caption{Runtime ECDF over all 2654 \Bobilib{} instances, without
    filtering. The denominator includes unsuccessful runs; only
    instances proven optimal within 3600 seconds contribute to the
    curves. BEERS uses version 0.5.2 with the literature preset;
    SOS1--Gurobi uses the new university-licensed campaign.
    The horizontal axis is logarithmic, with runtimes below 0.01 seconds
    displayed at 0.01 seconds. The analytically rejected Gurobi
    optimality claims on \texttt{mas74\_50\_50} and
    \texttt{mas76\_50\_50} count as unsuccessful; both instances remain
    in the denominator.}
  \label{fig:full-library-runtime-ecdf}
\end{figure}

\FloatBarrier

\printbibliography

\end{document}

%%% Local Variables:
%%% mode: latex
%%% TeX-master: t
%%% End: